\documentclass[12pt]{amsart}
\usepackage{amsmath,amsfonts,amsthm,amscd,stmaryrd, amssymb,mathrsfs,extarrows}
\SetSymbolFont{stmry}{bold}{U}{stmry}{m}{n}

\usepackage{enumitem}
\usepackage{hyperref}
\usepackage{tikz, tikz-cd}
\newtheorem{theorem}{Theorem}[section]

\newtheorem{proposition}[theorem]{Proposition}
\newtheorem{lemma}[theorem]{Lemma}

\theoremstyle{definition}
\newtheorem{definition}[theorem]{Definition}
\newtheorem{remark}[theorem]{Remark}

\newcommand{\id}{{\rm{id}}}

\newcommand{\CC}{\mathbb{C}}

\newcommand{\RR}{\mathbb{R}}

\newcommand{\cusp}{{\rm{cusp}}}

\newcommand{\Ric}{{\rm{Ric}}}
\newcommand{\Rm}{{\rm{Rm}}}
\newcommand{\Cal}{{\rm{Cal}}}
\newcommand{\Vol}{{\rm{Vol}}}
\newcommand{\TY}{{\rm{TY}}}
\newcommand{\CY}{{\rm{CY}}}
\newcommand{\Res}{{\rm{Res}}}
\newcommand{\mH}{{\rm{H}}}
\newcommand{\ACH}{{\rm{ACH}}}
\newcommand{\mT}{{\mathsf{T}}}

\usepackage{bm}

\renewcommand{\tilde}{\widetilde}

\usepackage[letterpaper]{geometry}
\numberwithin{equation}{section}

\begin{document}
\title[Cusp formation and Tian--Yau bubbles]{Cusp formation and Tian--Yau bubbles for \\ Cheng--Yau metrics}
\author{Mingyang Li}\address{Simons Center for Geometry and Physics, Stony Brook University, Stony Brook, NY 11794}\email{mingyang.li@scgp.stonybrook.edu}
\author{Hongyi Liu}\address{Department of Mathematics, University of California, Irvine, USA}\email{hongyi.liu@uci.edu}
\author{Jeff Viaclovsky}\address{Department of Mathematics, University of California, Irvine, USA}\email{jviaclov@uci.edu}
\date{December 9, 2026}
\begin{abstract} 
Let $M$ be a Fano manifold of complex dimension $n\geq 2$ with a smooth anticanonical divisor $E$. For a suitable Hermitian metric $h$ on $K_M^{-1}$ and a defining section $\sigma\in H^0(M,K_M^{-1})$ of $E$, the domains $M_R=\{-\log|\sigma|_h^2<R\}\subset M\setminus E$ are strictly pseudoconvex for regular values $R$. By the theorem of Cheng--Yau, for sufficiently large such $R$, these domains carry complete negative K\"ahler--Einstein metrics $g_{\CY,R}$. The geometry of these metrics near infinity is asymptotically complex hyperbolic (ACH). By a result of Tian--Yau, the manifold $M \setminus E$ admits a complete Calabi--Yau metric $g_{\TY}$, which is asymptotic to a natural Ricci-flat Calabi ansatz metric. A priori, there is no relation between the Tian--Yau metric and the Cheng--Yau metrics. However, we show that, as $R\to\infty$, an ACH Calabi cusp forms, a Tian--Yau metric bubbles off in a compact region, and the intermediate region collapses to one dimension. 
\end{abstract}
\maketitle

\setcounter{tocdepth}{1}
\hypersetup{bookmarksdepth=1}
\tableofcontents

\section{Introduction}
\label{s:intro}

The purpose of this paper is to describe a degeneration of Cheng--Yau metrics in which a complete cusp forms and an asymptotically Calabi Tian--Yau metric bubbles off. We begin by recalling the following existence theorem. 

\begin{theorem}[Cheng--Yau; van Coevering]
\label{t:CY}
Let $M$ be a compact K\"ahler manifold of complex dimension $n$, and let $\Omega \Subset M$ be a proper domain with smooth strictly pseudoconvex boundary. If $K_\Omega$ admits a Hermitian metric with positive curvature, then $\Omega$ admits a unique complete K\"ahler--Einstein metric $\omega_{\CY}$ satisfying
\begin{align}
\label{CYnorm}
    \Ric(\omega_{\CY})=-(n+1)\omega_{\CY}.
\end{align}
\end{theorem}
This theorem was proved by Cheng--Yau for pseudoconvex domains in $\CC^n$ and was extended by van Coevering; see \cite{ChengYau, vanC}. The geometry of the Cheng--Yau metric near the boundary is well-understood; it is asymptotically complex hyperbolic (ACH), see for example \cite{BiquardASEM, BiquardRollin, Matsumoto, vanC}.

Theorem~\ref{t:CY} is an abstract existence theorem; it is an interesting problem to understand the global geometry of the Cheng--Yau metrics. We consider this question in the following setting. Let $M$ be a Fano manifold of complex dimension $n\geq2$, let $E\subset M$ be a smooth anticanonical divisor, and set
\begin{align*}
    X=M\setminus E,
    \qquad
    L=N_{E/M}\simeq (K_M^{-1})|_E.
\end{align*}
By adjunction, $K_E$ is trivial. For a nowhere-vanishing holomorphic $k$-form $\Theta$, write $\Vol_\Theta=\frac{i^{k^2}}2\Theta\wedge\bar\Theta$. Choose a nowhere-vanishing holomorphic $(n-1)$-form $\Omega_E$ on $E$, normalized so that the unique Ricci-flat K\"ahler metric $\omega_E$ in $2\pi c_1(L)$ satisfies
\begin{align*}
    \omega_E^{n-1}=\Vol_{\Omega_E}.
\end{align*}
We denote its associated Riemannian metric by $g_E$. Let $h_0$ be a Hermitian metric on $L$ with curvature form $\omega_E$.
After extending $h_0$ to a suitable positively curved Hermitian metric $h$ on $K_M^{-1}$, choose a defining section $\sigma\in H^0(M,K_M^{-1})$ of $E$, normalized so that 
\begin{align*}
\operatorname{Res}_E(\sigma^{-1})=\Omega_E, 
\end{align*}
and define 
\begin{align*}
    M_R=\{p\in X:\tau(p)<R\},
\end{align*}
where $\tau=-\log|\sigma|_h^2$. Then $dd^c\tau>0$, so the regular level sets of $\tau$ are strictly pseudoconvex. Moreover, $K_X$ is trivialized by the holomorphic volume form $\Omega_X=\sigma^{-1}$. Multiplying the corresponding flat metric on $K_X$ by $e^{-\tau}$ gives a Hermitian metric with positive curvature.
Consequently, for all sufficiently large regular values $R$, the domain $M_R$ carries a complete Cheng--Yau metric $\omega_{\CY,R}$ normalized by \eqref{CYnorm}. The Riemannian metric associated with $\omega_{\CY,R}$ will be denoted by $g_{\CY,R}$.

Next, we recall that there is also a natural complete Calabi--Yau metric on $X$. To describe this, we first describe its asymptotic model. On $L^\times=L\setminus E$, we denote
\begin{align*}
    \tau_0=-\log|\xi|_{h_0}^2,  \qquad \eta_0=d^c\tau_0.
\end{align*}
On the end $\mathcal C=\{\tau_0>T_0\}$, where $T_0>1$ is a sufficiently large fixed constant, set $z=\tau_0^{1/n}$.
The Ricci-flat Calabi model is
\begin{align*}
    \bm{g_{\Cal}} =zg_E+\frac{n}{2} z^{n-1}dz^2+\frac{2}{n}z^{1-n}\eta_0^2. 
\end{align*}
This model is anisotropic: the horizontal directions along $E$ expand while the circle fibers collapse as $z \to \infty$. 
The Calabi--Yau metric on $X$ is described in the following theorem. 
\begin{theorem}[Tian--Yau; Hein--Sun--Viaclovsky--Zhang] The manifold $X$ admits a complete Ricci-flat K\"ahler metric $\omega_{\TY}=dd^c\psi_{\TY}$ in the zero K\"ahler class, normalized by
\begin{align*}
    \omega_{\TY}^n=\Vol_{\Omega_X}.
\end{align*}
For a sufficiently large choice of $T_0$, there are a compact set $K\Subset X$ and a diffeomorphism
\begin{align*}
    \Psi:\mathcal C\to X\setminus K
\end{align*}
such that, after scaling $h$ by a constant, $\Psi^*\tau=\tau_0$ and $\Psi^*g_{\TY}$ is exponentially asymptotic, with all derivatives, to $\bm{g_{\Cal}}$, where $g_{\TY}$ denotes the Riemannian metric associated with $\omega_{\TY}$.
\end{theorem}
The existence was proved in \cite{TYI}, and more precise asymptotics were developed in \cite{HSVZ} and \cite{HSVZ2}, where these metrics were referred to as asymptotically Calabi metrics. Note that the Cheng--Yau metric lives on $M_R \subset X$, but a priori there is no relation between the Cheng--Yau metric and the Tian--Yau metric.  
To understand this relation and to state our main theorem, we need one more ingredient.
\begin{theorem}[Calabi] For every $\epsilon>0$, the Calabi ansatz gives, on an annular domain in $L^\times$ and in the natural Calabi momentum coordinate $x \in (0, \infty)$, a negative K\"ahler--Einstein metric
\begin{align*}
    \bm{g_{\mH,\epsilon}}
    &=
    xg_E
    +\frac{x^{n-1}}{2(x^{n+1}+\epsilon^n)}\,dx^2
    +2\frac{x^{n+1}+\epsilon^n}{x^{n-1}}\,\eta_0^2.
\end{align*}
The end as $x \to \infty$ is complete and ACH, while $x=0$ is a finite-distance horn singularity. In the $x$-coordinate, as $\epsilon \to 0$, these metrics converge smoothly on compact subsets to the Calabi cusp metric
\begin{align*}
    \bm{g_{\cusp}}
    &=
    xg_E+\frac{1}{2x^2}\,dx^2+2x^2\eta_0^2.
\end{align*}
This metric is complete, with a cusp as $x\to 0$ and an ACH end as $x\to\infty$.
\end{theorem}
These metrics are classical consequences of the Calabi ansatz; see \cite{Calabi1979}. 
The relation between $x$ and the bundle coordinate $\tau_0$ will be described in Subsection~\ref{ss:Negative KE Calabi}. We will denote this complete Calabi cusp model by $(\mathcal{M}_{\cusp}, \bm g_{\cusp})$.

As $R \to \infty$, the domains $M_{R}$ exhaust $M \setminus E$, so it is natural to ask what happens to $\omega_{\CY, R}$ and, in particular, whether there is any relation to $\omega_{\TY}$.  Our main theorem answers this question.
\begin{theorem}
\label{t:main}
For any sequence $R_i \to \infty$, the Cheng--Yau metrics $g_{\CY,R_i}$ on $M_{R_i}$ have the following limits.
\begin{enumerate}[label=\textup{(\roman*)}]
\item\label{main:i} \emph{(Tian--Yau bubble limit.)} There exist scaling factors $\Lambda_{R_i} > 0$ satisfying $\Lambda_{R_i}\asymp R_i^{(n+1)/n}$ such that, under the natural inclusions $M_{R_i}\subset X$,
\begin{align*}
    \left(M_{R_i}, \Lambda_{R_i} g_{\CY,R_i}\right)
    \longrightarrow (X,g_{\TY})
\end{align*}
smoothly on compact subsets, where $[\omega_{\TY}]=0$ in $H^2(X,\mathbb R)$. 

\item\label{main:ii} \emph{(One-dimensional collapsed limits.)}
Let $p_i\in M_{R_i}$ satisfy $R_i-\tau(p_i)\rightarrow\infty$. If $\tau(p_i)R_i^{-1} \rightarrow 1$, then in the pointed Gromov--Hausdorff topology,
\begin{align*}
    (M_{R_i},g_{\CY,R_i},p_i)
    \longrightarrow
    (\mathbb R,dt^2,0).
\end{align*}
If instead $\tau(p_i) R_i^{-1} \rightarrow \vartheta\in[0,1)$, then, for some $q_\vartheta\in[0,\infty)$, in the pointed Gromov--Hausdorff topology,
\begin{align*}
    (M_{R_i},g_{\CY,R_i},p_i)
    \longrightarrow
    ([0,\infty),dt^2,q_\vartheta).
\end{align*}

\item\label{main:iii} \emph{(Calabi ACH cusp limit.)} Fix constants $a>b>0$, and let $p_i\in M_{R_i}$ satisfy $R_i-a<\tau(p_i)<R_i-b$. After passing to a subsequence, there is a point $p_\infty\in\mathcal M_{\cusp}$ such that, in the pointed smooth Cheeger--Gromov topology,
\begin{align*}
    (M_{R_i},g_{\CY,R_i},p_i)
    \longrightarrow
    (\mathcal M_{\cusp},\bm{g_{\cusp}},p_\infty).
\end{align*}

\item\label{main:iv} \emph{(Complex hyperbolic space limit.)} Let $p_i\in M_{R_i}$ satisfy $R_i - \tau(p_i)\to 0$. 
Then there is a point $p_\infty\in \mathbb{CH}^n$ such that, in the pointed smooth Cheeger--Gromov topology,
\begin{align*}
    (M_{R_i},g_{\CY,R_i},p_i)
    \longrightarrow
    (\mathbb{CH}^n, g_{\mathbb{CH}^n},p_\infty).
\end{align*}
\end{enumerate}
\end{theorem}

\begin{figure}[!ht]
\centering
\begin{tikzpicture}[>=stealth]

\fill[red!20]
  (4,.16) -- (4.5,.19) -- (4.5,-.19) -- (4,-.16) -- cycle;

\draw[gray!55,thin,densely dashed] (4.25,.17)
  arc[start angle=90,end angle=270,x radius=.05,y radius=.17];
\draw[gray!65,thin] (4.25,-.17)
  arc[start angle=-90,end angle=90,x radius=.05,y radius=.17];

\draw[gray!55,thin,densely dashed] (5.7,.25)
  arc[start angle=90,end angle=270,x radius=.06,y radius=.25];
\draw[gray!65,thin] (5.7,-.25)
  arc[start angle=-90,end angle=90,x radius=.06,y radius=.25];

\draw[gray!55,thin,densely dashed] (6.7,.31)
  arc[start angle=90,end angle=270,x radius=.07,y radius=.31];
\draw[gray!65,thin] (6.7,-.31)
  arc[start angle=-90,end angle=90,x radius=.07,y radius=.31];

\draw[gray!55,thin,densely dashed] (7.8,.40)
  arc[start angle=90,end angle=270,x radius=.09,y radius=.40];
\draw[gray!65,thin] (7.8,-.40)
  arc[start angle=-90,end angle=90,x radius=.09,y radius=.40];

\draw[gray!55,thin,densely dashed] (9,.61)
  arc[start angle=90,end angle=270,x radius=.12,y radius=.61];
\draw[gray!65,thin] (9,-.61)
  arc[start angle=-90,end angle=90,x radius=.12,y radius=.61];

\draw[gray!55,thin,densely dashed] (10.2,1.17)
  arc[start angle=90,end angle=270,x radius=.17,y radius=1.17];
\draw[gray!65,thin] (10.2,-1.17)
  arc[start angle=-90,end angle=90,x radius=.17,y radius=1.17];

\draw[gray!55,thin,densely dashed] (11.2,2.20)
  arc[start angle=90,end angle=270,x radius=.24,y radius=2.20];
\draw[gray!65,thin] (11.2,-2.20)
  arc[start angle=-90,end angle=90,x radius=.24,y radius=2.20];

\draw (2.65,0)
  .. controls (2.65,.28) and (2.87,.50) .. (3.15,.50)
  .. controls (3.27,.50) and (3.39,.44) .. (3.47,.38)
  .. controls (3.55,.32) and (3.62,.23) .. (3.70,.19)
  .. controls (3.80,.14) and (3.83,.15) .. (4,.16)
  .. controls (4.17,.17) and (4.33,.18) .. (4.5,.19)
  .. controls (5.5,.24) and (6.5,.28) .. (7.5,.37)
  .. controls (8.17,.44) and (8.83,.52) .. (9.5,.80)
  .. controls (10,1) and (10.5,1.33) .. (11,1.96)
  .. controls (11.37,2.42) and (11.73,3.06) .. (12.1,4);

\draw (2.65,0)
  .. controls (2.65,-.28) and (2.87,-.50) .. (3.15,-.50)
  .. controls (3.27,-.50) and (3.39,-.44) .. (3.47,-.38)
  .. controls (3.55,-.32) and (3.62,-.23) .. (3.70,-.19)
  .. controls (3.80,-.14) and (3.83,-.15) .. (4,-.16)
  .. controls (4.17,-.17) and (4.33,-.18) .. (4.5,-.19)
  .. controls (5.5,-.24) and (6.5,-.28) .. (7.5,-.37)
  .. controls (8.17,-.44) and (8.83,-.52) .. (9.5,-.80)
  .. controls (10,-1) and (10.5,-1.33) .. (11,-1.96)
  .. controls (11.37,-2.42) and (11.73,-3.06) .. (12.1,-4);

\draw[dashed,dash pattern={on 1pt off 1pt}] (12.1,-4) -- (12.1,4);

\draw (3.28,-.02) arc[radius=.20,start angle=45,end angle=135];
\draw (3.38,.05) arc[radius=.33,start angle=-45,end angle=-135];

\node[align=center] (tylabel) at (2.05,2)
  {Rescaled Tian--Yau\\metric};
\draw[->,thin] (tylabel) -- (3.02,.55);

\node[align=center] (damagelabel) at (4.25,-2.05) {Damage zone};
\draw[->,thin] (damagelabel) -- (4.25,-.23);

\node[align=center] (collapselabel) at (8.05,2.55)
  {One-dimensional collapse\\as $R\to\infty$};
\draw[->,thin] (collapselabel) -- (7.1,.41);

\node[align=center] (hornlabel) at (9.15,-2.45) {Calabi horn metric};
\draw[->,thin] (hornlabel) -- (10,-1.11);

\node[align=center] (achlabel) at (13.25,1.55) {Complete\\ACH end};
\draw[->,thin] (achlabel) -- (12.1,0);

\draw[<->] (2.1,5) -- (14,5);
\node[below] at (14,5) {$\tau$};

\node[above] at (3.8,5) {$R^\alpha$};
\fill (4,5) circle[radius=1pt];
\draw[dashed,very thin] (4,5) -- (4,.16);

\node[above] at (4.7,5) {$2R^\alpha$};
\fill (4.5,5) circle[radius=1pt];
\draw[dashed,very thin] (4.5,5) -- (4.5,.19);

\node[above] at (12.1,5) {$R$};
\fill (12.1,5) circle[radius=1pt];
\draw[dashed,very thin] (12.1,5) -- (12.1,4);

\end{tikzpicture}
\caption{Illustration of the Cheng--Yau metric for $R \gg 0$.}
\label{f:gluing}
\end{figure}
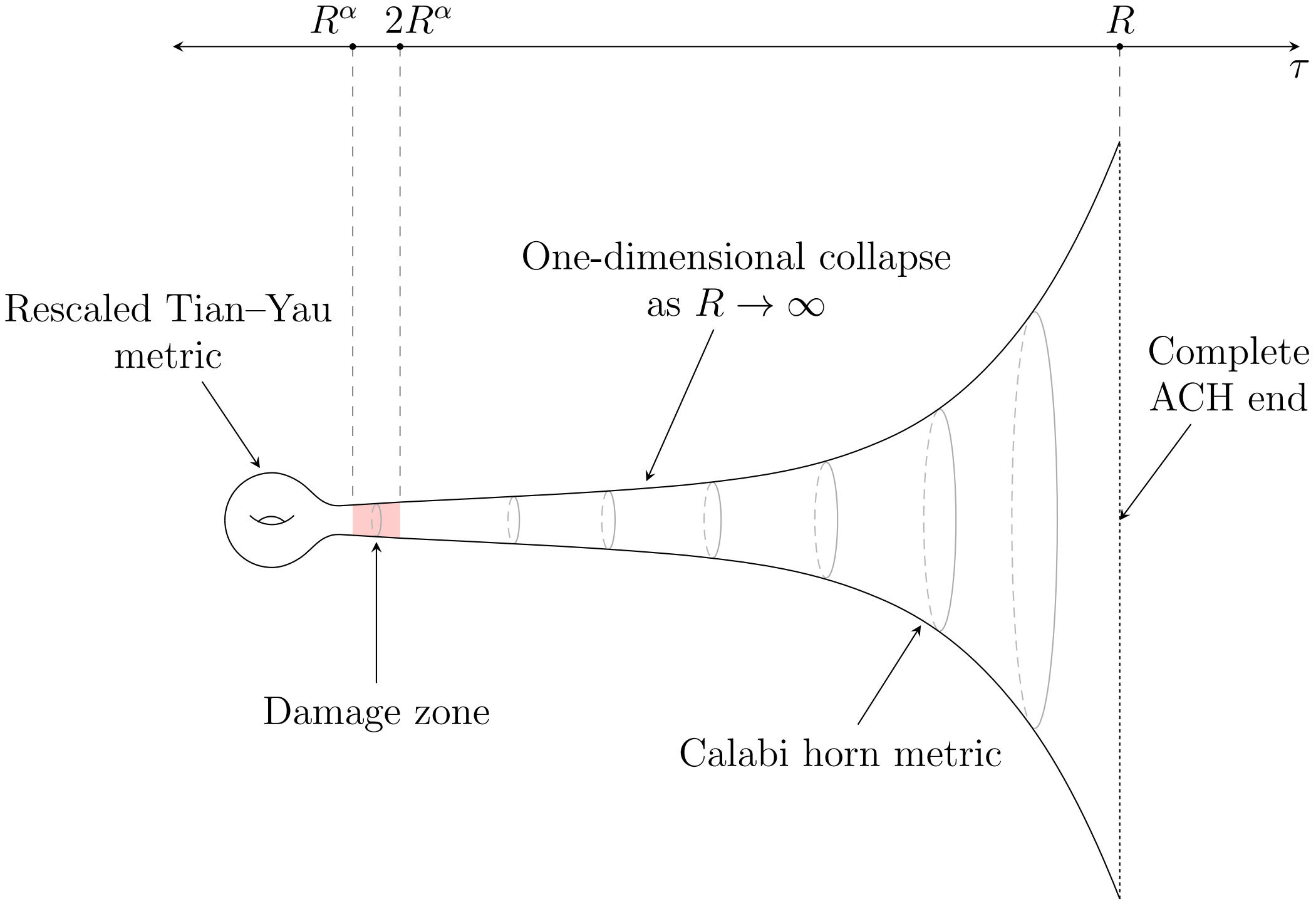

Theorem~\ref{t:main} describes the principal geometric features of the degeneration: a Tian--Yau metric bubbles off in the compact region, an increasingly long intermediate region collapses to one dimension, and a complete Calabi cusp appears in the unrescaled limit near the boundary. When $n=2$, the metric $g_E$ is flat, and the line collapse has locally uniformly bounded curvature; in the half-line case, the same statement holds on compact subsets of the interior, away from the endpoint corresponding to the shrinking Tian--Yau region. When $n>2$, however, $g_E$ is nonflat, and the Riemann curvature is not uniformly bounded in the collapsing region.
Nevertheless, the local geometry can still be resolved by rescaling at the regularity scale $r_R$ (see Section~\ref{s:approx}); the resulting higher-dimensional local models are described in Subsection~\ref{ss:limits}.
These limits also hold for the Cheng--Yau metrics.
Figure~\ref{f:gluing} illustrates the geometry of the degeneration.

\begin{remark} The cohomology condition 
\begin{align}
\label{e:cc}
[\omega_{\TY}]=0 \in H^2(M \setminus E, \RR)
\end{align}
is a necessary consequence of the K\"ahler--Einstein condition of the Cheng--Yau metric. 
Indeed, since 
\begin{align*}
2\pi c_1(K_{M_R}^{-1})=-(n+1) [\omega_{\CY,R}]
\end{align*} 
and $K_{M_R}$ is trivial, $[\omega_{\CY,R}]$ is trivial in $H^2(M_R, \RR)$. Let $C$ be any singular $2$-cycle on $X$. Since the image of $C$ is contained in $M_R$ for all $R$ sufficiently large, from the convergence in \ref{main:i} of Theorem~\ref{t:main},
\begin{align*}
    \int_C \omega_{\TY}=\lim_{i\rightarrow\infty}\int_C \Lambda_{R_i} \omega_{\CY, R_i}=0.
\end{align*}
Since this is true for any~$C$, the condition~\eqref{e:cc} holds. 

However, \eqref{e:cc} is automatic in dimensions $n \geq 3$. That is, \textit{any} exponentially asymptotically Calabi metric in the Fano case satisfies this condition (but not necessarily for weak Fano). In fact, consider the following portion of the long exact sequence in cohomology with $\mathbb{R}$-coefficients,
\begin{align*}
    H^1(E) \rightarrow H^2(M,E) \rightarrow H^2(M) \rightarrow H^2(E).
\end{align*}
By the Lefschetz hyperplane theorem, $H^1(E)\simeq \{0\} $, and the last arrow is injective (the latter is not necessarily true for weak Fano);
therefore $H^2_c(M \setminus E) \simeq H^2(M,E)\simeq \{0\}$.
Any class $\mathfrak{k} \in \operatorname{im}( H^2_c(M \setminus E) \rightarrow H^2(M \setminus E) )$ then necessarily vanishes, so \eqref{e:cc} holds by \cite{HSVZ2}. 
Thus, for $n > 2$, \eqref{e:cc} is not a restriction. When $n=2$, however, this can be a genuine restriction on the Tian--Yau bubble.
\end{remark}

\subsection{Relation to other works}
This paper is inspired in part by a result of Fu--Hein--Jiang, who study a family of smooth general type surfaces developing an isolated elliptic singularity and prove that the K\"ahler--Einstein metrics develop a complex hyperbolic cusp in the limit, with an ALH$^*$ Tian--Yau gravitational instanton bubbling off as the smoothing parameter tends to zero; see \cite{FHJ}. Their construction provides an important model for ours. In both problems, one solves a Monge--Amp\`ere equation around an approximate metric containing a Calabi horn transition region, the limiting radial operator has a one-dimensional obstruction, and the obstruction is removed using the freedom to add a constant to the Ricci potential.

However, there are some key differences with \cite{FHJ}.
We work on the fixed complex manifold $X=M\setminus E$ and on an exhaustion by strictly pseudoconvex domains, rather than on a smoothing of a singular surface. Since the Calabi horn already has an ACH end, our approximate metric has only two pieces, joined across a single damage zone. 
Also, our construction works in every complex dimension. This is nontrivial because, as pointed out above, $E$ is nonflat when $n > 2$. In this case, the radial scale $\ell_R$ is different from the geometric regularity scale $r_R$ (see Definition~\ref{d:scales}). 
We therefore define mixed-scale weighted H\"older norms which weight the radial and mean-zero components differently.  The one-dimensional obstruction space only arises for limits of radial functions in the contradiction argument. For the mean-zero component, an additional limit modeled on $E \times \RR$ can arise a priori; we rule this out.

Our work was also influenced by the work of Biquard--Guenancia~\cite{BG1}. In that work, they considered the degeneration of positive K\"ahler--Einstein metrics on a Fano manifold $M$ with conical singularities along a smooth anticanonical divisor $E$. They proved that, as the cone angle tends to zero, the Tian--Yau metric bubbles off and the metrics collapse to an interval. Their argument also uses a Calabi ansatz (but in the positive case with a conical singularity), a Tian--Yau bubble, and a separation of radial and nonradial behavior. But the geometric settings of the two papers are rather different: they analyze positive edge-cone metrics on a fixed compact pair, while we analyze negative complete metrics on expanding domains with an ACH boundary.

\subsection{Outline of the paper}
In Section~\ref{s:Calabi model}, we begin by describing the Ricci-flat Calabi model, the asymptotically Calabi Tian--Yau metric, and the negative K\"ahler--Einstein Calabi horn and cusp metrics. In Section~\ref{s:approx}, we construct the approximate metric, introduce the radial and regularity scales, and prove the approximate metric is K\"ahler. 
In Section~\ref{s:curv}, we prove uniform ACH asymptotics, prove the necessary curvature estimates, and describe the relevant pointed limits. In Section~\ref{s:norms}, we define the mixed-scale weighted H\"older norms and prove the fundamental Schauder estimate.
In Section~\ref{s:linopobs}, we study the linearized operator, identify a one-dimensional obstruction space, and prove the uniform invertibility modulo that obstruction. Finally, in Section~\ref{s:nonlin} we solve the nonlinear equation modulo cokernel and prove that the obstruction can be removed. We also identify the resulting metric with the Cheng--Yau metric and complete the proofs of the limiting statements in Theorem~\ref{t:main}. 

\subsection{Conventions} 
We use $d^c=\frac{i}{2}(\bar\partial-\partial)$, so $dd^c=i\partial\bar\partial$, and $\Delta_\omega u=\operatorname{tr}_\omega(dd^c u)$.
For positive quantities $A$ and $B$, the notation $A\asymp B$ means that there is a constant $C\geq1$ such that $C^{-1}B\leq A\leq CB$, and $A=O(B)$ means that $|A|\leq CB$ for a constant $C$.
Unless otherwise stated, $C$ is independent of $R$.

\subsection{AI statement}
We used OpenAI's ChatGPT to help prove the uniform ACH asymptotics in
Lemma~\ref{l:ACH} and to help streamline our original proofs of the other estimates
in Sections~\ref{s:curv} and~\ref{s:norms}. We also used it to polish the presentation throughout the paper. The authors take full responsibility
for the contents of the paper.

\subsection{Acknowledgements}
The third author was partially supported by NSF Grant DMS-2404195.

\section{Calabi model spaces}
\label{s:Calabi model}

Let $(M,J)$ be a Fano manifold of complex dimension $n\geq 2$ and $E$ be a smooth anticanonical divisor. By the adjunction formula, $K_E$ is trivial, and $L:=N_{E/M}\simeq (K_M^{-1})|_E$ is an ample line bundle over $E$. We let $J_0$ denote the complex structure on $L$.
Take a nowhere-vanishing holomorphic volume form $\Omega_E$ on $E$ normalized so that
\begin{align*}
    \frac{i^{(n-1)^2}}{2}\int_E\Omega_E\wedge\bar\Omega_E=(2\pi)^{n-1}
    \int_Ec_1(L)^{n-1}
\end{align*}
For a nowhere-vanishing holomorphic $k$-form $\Theta$ on a complex $k$-manifold, we set 
\begin{align*}
    \Vol_{\Theta}:=\frac{i^{k^2}}{2}\Theta\wedge\bar\Theta.
\end{align*}
There is a unique Ricci-flat K\"ahler metric $\omega_E$ in $2\pi c_1(L)$ such that 
\begin{align*}
    \omega_E^{n-1}=\Vol_{\Omega_E}.
\end{align*}
We denote the associated Riemannian metric by $g_E$.

We choose a smooth Hermitian metric $h_0$ on $L$ with curvature form $\omega_E$, and set 
\begin{align*}
    \tau_{0}:=-\log |\xi|_{h_{0}}^2 \quad \text{on}\quad L^\times:=L\setminus E,
\end{align*}
so that $dd^c_{J_0}\tau_0=\pi^*\omega_E$ on $L^\times$, where $\pi: L^\times \rightarrow E$ is the projection.
Then we choose a smooth Hermitian metric $h$ on $K_M^{-1}$ that extends 
\begin{align}\label{eq:A_equation}
    e^{-A}h_0
\end{align}
on $L$, for $A \in \RR$ to be chosen later, such that its curvature form $\omega_M:=-dd^c_J\log h$ is a K\"ahler form on $M$ and $\omega_M|_E=\omega_E$. 
Let $\sigma\in H^0(M,K_M^{-1})$ be a defining section of $E$, normalized as in the introduction so that $\Res_E(\sigma^{-1})=\Omega_E$. Define
\begin{align*}
    \tau:=-\log|\sigma|_h^2 \quad \text{on}\quad X:=M\setminus E.
\end{align*}
Then on $X$, we have 
\begin{align} 
\label{e:ddctau}
dd^c\tau=\omega_M>0. 
\end{align}

\subsection{Ricci-flat Calabi model}
\label{ss:Ricci-flat Calabi model}
Set 
\begin{align*}
    \mathcal{C}=\{\xi\in L^\times\mid -\log|\xi|_{h_0}^2>T_0\}.
\end{align*}
On $\mathcal{C}$, define
\begin{align*}
    \eta_0:=d^c_{J_0}\tau_0, \quad z:=\tau_0^{1/n}, \quad \Omega_{\Cal}:=-\partial\tau_0\wedge \Omega_E.
\end{align*}
With a local holomorphic frame $e$ for $L$, write $\xi=\xi_ee$. Then 
\begin{align*}
    \tau_0=-\log|\xi_e|^2-\log|e|_{h_0}^2,
\end{align*}
which gives 
\begin{align*}
    \partial\tau_0=-\frac{d\xi_e}{\xi_e}-\partial\log|e|_{h_0}^2.
\end{align*}
Therefore, locally $\Omega_{\Cal}=\frac{d\xi_e}{\xi_e}\wedge\Omega_E$, and $\Omega_{\Cal}$ is holomorphic on $L^\times$. Its residue along $E$ is $\Res_E(\Omega_{\Cal})=\Omega_E$.

Define $\bm{\psi_{\Cal}}:=\frac{n}{n+1}z^{n+1}$. Then $d^c\bm{\psi_{\Cal}}=z\eta_0$ and 
\begin{align*}    
    \bm{\omega_{\Cal}}:=dd^c\bm{\psi_{\Cal}}=z\omega_E+dz\wedge\eta_0
\end{align*}
is a K\"ahler form on $\mathcal{C}$, and the corresponding metric is
\begin{align*}
    \bm{g_{\Cal}}:=zg_E+\frac{n}{2} z^{n-1}dz^2+\frac{2}{n}z^{1-n}\eta_0^2.
\end{align*}
We have 
\begin{align}\label{CM0vol}
    \bm{\omega_{\Cal}}^n=nz^{n-1}dz\wedge\eta_0\wedge \omega_E^{n-1}
    =d\tau_0\wedge d^c\tau_0\wedge \omega_E^{n-1}
    =\frac{i^{n^2}}{2}\Omega_{\Cal}\wedge\bar{\Omega}_{\Cal}.
\end{align}
Since $\Omega_{\Cal}$ is holomorphic, $\bm{\omega_{\Cal}}$ is Ricci-flat K\"ahler, which is the \emph{Calabi metric}.
We let $\nabla_{\Cal}$ denote the Levi-Civita connection of $\bm{g_{\Cal}}$.

\subsection{Tian--Yau metric}
\label{ss:TY}

Back to the setting at the beginning of Section~\ref{s:Calabi model}, 
set $\Omega_X:=\sigma^{-1}$, which is a holomorphic volume form on $X$. Then by \cite{TYI} and the asymptotics in \cite{HSVZ,HSVZ2}, we have the \emph{Tian--Yau metric} on $X$. We state the following special case in the zero cohomology class, with a small addition involving $\tau$.
\begin{theorem}
\label{t:TY}
    There exist a complete Ricci-flat K\"ahler metric $\omega_{\TY}=dd^c\psi_{\TY}$ on $X$, a constant $T_0>1$, a diffeomorphism  
    \begin{align*}
        \Psi:\mathcal{C}\to X\setminus K,
    \end{align*}
    with $K\Subset X$ compact, and constants $\delta_0>0,C_k>0$, for every $k\geq 0$, such that
\begin{enumerate}
    \item $\omega_{\TY}^n=\Vol_{\Omega_X}$;
    \item $|\nabla_{\Cal}^k(\Psi ^*J-J_{0})|_{\bm{g_{\Cal}}}+|\nabla_{\Cal}^k(\Psi ^*\omega_{\TY}-\bm{\omega_{\Cal}})|_{\bm{g_{\Cal}}}+|\nabla_{\Cal}^k(\Psi ^*\Omega_{X}-\Omega_{\Cal})|_{\bm{g_{\Cal}}}\leq C_ke^{-\delta_0\tau_0^{1/2}}$;
    \item $|\nabla_{\Cal}^k(\Psi ^*\psi_{\TY}-\bm{\psi_{\Cal}})|_{\bm{g_{\Cal}}}\leq C_ke^{-\delta_0\tau_0^{1/2}}$.
\end{enumerate}
Furthermore, we can choose $A\in\mathbb{R}$ in \eqref{eq:A_equation} such that $\Psi^*\tau=\tau_0$.
\end{theorem}
\begin{proof} For $A=0$, as explained in Theorem~2.9 of \cite{HSVZ2}, there is a suitable constant $B$ such that there exists a Ricci-flat K\"ahler metric $\omega_{\TY}=dd^c\psi_{\TY}$ satisfying
    \begin{align*}
        \omega_{\TY}^n=\Vol_{\Omega_X},
    \end{align*}
    and, on the end, the potential $\psi_{\TY}=v_B+\varphi$ satisfies
    \begin{align}
    \label{eq:HSVZ potential asymptotic}
        |\nabla^k_{\TY}\varphi|_{g_{\TY}}=O(e^{-\delta_0\tau^{1/2}}).
    \end{align}
    Here $g_{\TY}$ is the Riemannian metric associated with $\omega_{\TY}$ and $v_B$ is the potential function 
    \begin{align*}
        v_B=\frac{n}{n+1}(-\log|\sigma|_{h}^2+B)^{\frac{n+1}{n}}.
    \end{align*}

    We now construct the diffeomorphism $\Psi$. Applying the tubular neighborhood theorem and then an exponentially small radial adjustment, we obtain a diffeomorphism $\Psi_0$ between tubular neighborhoods of $E\subset L$ and $E\subset M$ such that
    \begin{itemize}
        \item $\Psi_0|_E=\id_E$, and $d\Psi_0|_E$ is complex-linear and induces the identity on the normal bundle $N_{E/M}=L$;
        \item $\tau_0=\Psi_0^*\tau$ on $\mathcal{C}$.
    \end{itemize}
    Let $\Psi$ be the composition of $\Psi_0$ with fiberwise scaling by $e^{B/2}$ on $L$, and choose $T_0$ sufficiently large so that both $\Psi_0$ and $\Psi$ are defined on $\mathcal C$. Restricting $\Psi$ to $\mathcal C$, we get a diffeomorphism $\Psi:\mathcal C\to X\setminus K$ with $\Psi^*(\tau+B)=\tau_0$. Note that $d\Psi_0|_E$ induces the identity on the normal bundle and $\Res_E\Omega_X=\Omega_E$, so the leading logarithmic terms of $\Psi_0^*\Omega_X$ and $\Omega_{\Cal}$ agree. After scaling to $\Psi$ and comparing coefficients in local logarithmic coframes, we get
    \begin{align*}
        |\Psi^*J-J_0|+|\Psi^*\Omega_X-\Omega_{\Cal}|=O(|\xi|_{h_0}).
    \end{align*}
    Passing to the Calabi norm and taking covariant derivatives introduces at most polynomial factors in $\tau_0$, which can be absorbed by decreasing $\delta_0$. Therefore
    \begin{align}
    \label{eq:asymptotic rate of complex structure}
        |\nabla_{\Cal}^k(\Psi^*J-J_0)|_{\bm{g_{\Cal}}}
        +|\nabla_{\Cal}^k(\Psi^*\Omega_X-\Omega_{\Cal})|_{\bm{g_{\Cal}}}=O(e^{-\delta_0\tau_0}).
    \end{align}
    Finally, choosing $A=B$, we obtain $\Psi^*\tau=\tau_0$. From this and \eqref{eq:HSVZ potential asymptotic}, we obtain the asymptotic relation between $\psi_{\TY}$ and $\bm{\psi_{\Cal}}$. Taking $dd^c$ and using \eqref{eq:asymptotic rate of complex structure} then gives the metric asymptotics.
\end{proof}

\subsection{Negative K\"ahler--Einstein Calabi model}
\label{ss:Negative KE Calabi}

On $L^\times$, consider a radial potential $\bm{\psi}(\tau_0)$ and set
\begin{align}
\label{e:xtau0}
    x=\frac{d\bm{\psi}}{d\tau_0}>0,
    \qquad
    \dot x=\frac{dx}{d\tau_0}>0.
\end{align}
The associated K\"ahler form $\bm\omega=dd^c\bm\psi(\tau_0)$ and metric $\bm g$ are
\begin{align}
\label{eq:Calabi ansatz form}
    \bm{\omega}
    =x\omega_E+dx\wedge\eta_0,\qquad \bm{g}
    =xg_E+\frac{1}{2\dot x}dx^2+2\dot x\,\eta_0^2.
\end{align}
Moreover,
\begin{align*}
    \bm{\omega}^n
   =n x^{n-1}dx\wedge\eta_0\wedge\omega_E^{n-1}
    =n x^{n-1}\dot x\,
    d\tau_0\wedge\eta_0\wedge\omega_E^{n-1}
    =n x^{n-1}\dot x\,
    \frac{i^{n^2}}{2}\Omega_{\Cal}\wedge\overline{\Omega}_{\Cal}.
\end{align*}
It follows that
\begin{align*}
    \Ric(\bm{\omega})
    =-dd^c\log(x^{n-1}\dot x).
\end{align*}
Thus the equation
\begin{align*}
    \Ric(\bm{\omega})=-(n+1)\bm{\omega}
\end{align*}
reduces to
\begin{align*}
    \frac{d}{dx}\bigl(x^{n-1}\dot x\bigr)
    =(n+1)x^n,
\end{align*}
and hence
\begin{align}\label{eq:Calabi ansatz potential equation}
    x^{n-1}\dot x=x^{n+1}+C
\end{align}
for some constant $C$.

For $C>0$, write $ C=\epsilon^n,\, \epsilon>0.
$ Then we have 
\begin{align}
    \label{e:xprime}
    \dot{x}
    &=\frac{x^{n+1}+\epsilon^n}{x^{n-1}}>0.
\end{align}
Then \eqref{eq:Calabi ansatz form} and \eqref{eq:Calabi ansatz potential equation} give rise to the metric
\begin{align}\label{eq:horn metric}
    \bm{g_{\mH,\epsilon}}
    =xg_E
    +\frac{x^{n-1}}{2(x^{n+1}+\epsilon^n)}dx^2
    +2\frac{x^{n+1}+\epsilon^n}{x^{n-1}}\eta_0^2,
    \qquad x\in(0,\infty).
\end{align}
We denote the corresponding potential, normalized to vanish at $x=0$, by
\begin{align}\label{eq:horn potential}
    \bm{\psi_{\mH,\epsilon}}
    :=\frac{1}{n+1}
    \log\left(\frac{x^{n+1}+\epsilon^n}{\epsilon^n}\right).
\end{align}
Since
\begin{align*}
    \frac{d\tau_0}{dx}
    =\frac{x^{n-1}}{x^{n+1}+\epsilon^n},
\end{align*}
we choose the integration constant so that $\tau_0=t_\epsilon(x)$, where
\begin{align}\label{eq:horn t}
    t_\epsilon(x)
    :=\int_0^x
    \frac{s^{n-1}}{s^{n+1}+\epsilon^n}\,ds.
\end{align}
Its range is $(0,\mT_\epsilon)$, where
\begin{align*}
    \mT_\epsilon
    =c_n\epsilon^{-n/(n+1)},
    \qquad
    c_n:=\int_0^\infty
    \frac{s^{n-1}}{s^{n+1}+1}\,ds.
\end{align*}

The metric $\bm{g_{\mH,\epsilon}}$ is complete near $x=\infty$ and is asymptotically complex hyperbolic (ACH). Indeed, setting $q=x^{-1}$, we obtain
\begin{align*}
    \bm{g_{\mH,\epsilon}}
    =
    \frac{dq^2}{2q^2(1+\epsilon^n q^{n+1})}
    +\frac{g_E}{q}
    +\frac{2(1+\epsilon^n q^{n+1})}{q^2}\eta_0^2.
\end{align*}
The CR structure at conformal infinity is precisely the CR structure induced on the unit circle bundle $P=\{\xi\in L:|\xi|_{h_0}=1\}=\{\tau_0=0\}\subset L^\times$. Every level hypersurface $\{\tau_0=c\}$ is identified with $P$ by fiberwise holomorphic scaling, which preserves the induced CR structure. We use the standard terminology for ACH metrics; see, for example, \cite{BiquardASEM,BiquardRollin}.

The limiting case $C=0$ gives the complete cusp metric
\begin{align*}
    \bm{g_{\cusp}}
    =xg_E+\frac{1}{2x^2}dx^2+2x^2\eta_0^2,
    \qquad x\in(0,\infty).
\end{align*}
In this case one may take $\tau_0=-x^{-1}$, so the cusp model is realized on
\begin{align*}
    \mathcal M_{\cusp}=\{\tau_0<0\}\subset L^\times.
\end{align*}

\section{The approximate metric}
\label{s:approx}

Let $M$ be a smooth Fano manifold and $E$ a smooth anticanonical divisor. As discussed in Section~\ref{s:Calabi model}, the Tian--Yau metric $g_{\TY}$ on $X=M\setminus E$ is asymptotic to the Calabi model metric on $\mathcal{C}$ via the diffeomorphism $\Psi:\mathcal{C}\to X\setminus K$.
Recall also that $\tau=-\log|\sigma|^2_h$ on $X$ and $\Psi^*\tau=\tau_0$. After modifying $h$ only on a compact subset of $X$, we can further assume that $\tau>\frac12$ on $X$.
Indeed, we may replace $\tau$ by a smooth strictly increasing convex function of $\tau$ which is greater than $\frac12$ and equals $\tau$ for $\tau\geq1$. This preserves $dd^c\tau>0$, leaves $h_0$ and the end unchanged, and hence preserves the asymptotics in Theorem~\ref{t:TY} without changing any sufficiently large sublevel set. 

For sufficiently large regular values $R$, define
\begin{align*}
    M_R:=\{p\in X\mid \tau(p)<R\}.
\end{align*}
This is a strictly pseudoconvex domain with smooth boundary. There is a complete Cheng--Yau metric $\omega_{\CY,R}=dd^c\psi_{\CY,R}$ on $M_R$, normalized such that
\begin{align*}
    \Ric(\omega_{\CY,R})=-(n+1)\omega_{\CY,R}.
\end{align*}
In this section, we construct a potential that approximates $\psi_{\CY,R}$.

For each sufficiently large $R$, we choose $\epsilon_R$ such that $\mT_{\epsilon_R}=R$, that is,
\begin{align*}
    \epsilon_R=\left(\frac{c_n}{R}\right)^{(n+1)/n}.
\end{align*}
The scaling factor in Theorem~\ref{t:main} is $\Lambda_R=(n^{1/n}\epsilon_R)^{-1}$. 

Recall that the potential $\bm{\psi_{\mH,\epsilon_R}}$, as a function of $x$, is given by \eqref{eq:horn potential}, where $x$ is related to $\tau_0$ via $\tau_0=t_{\epsilon_R}(x)$. The function $t_{\epsilon_R}$ maps $(0,\infty)$ bijectively to $(0,R)$, and the potential $\bm{\psi_{\mH,\epsilon_R}}$ is defined on
\begin{align*}
    \{0<\tau_0<R\}\subset L^\times.
\end{align*}
We then push forward $\bm{\psi_{\mH,\epsilon_R}}$ to $X\setminus K$ via the diffeomorphism $\Psi:\mathcal{C}\to X\setminus K$. Since $\mathcal{C}=\{\xi\in L^\times\mid \tau_0(\xi)>T_0\}$, the pushforward $\bm{\psi_{\mH,\epsilon_R}}\circ\Psi^{-1}$ lives on
\begin{align*}
    \{p\in X\mid T_0<\tau(p)<R\}.
\end{align*}
In the following, we denote the pushforward $\bm{\psi_{\mH,\epsilon_R}}\circ\Psi^{-1}$ by $\psi_{\mH,\epsilon_R}$, and the pushforward $(\Psi^{-1})^*\bm{\omega_{\mH,\epsilon_R}}$ by $\omega_{\mH,\epsilon_R}$. The potential $\bm{\psi_{\Cal}}$ can similarly be pushed forward to the above region, and we denote it by $\psi_{\Cal}$. Since $\Psi^*\tau=\tau_0$, we have
\begin{align*}
    \psi_{\Cal}=\frac{n}{n+1}\tau^{\frac{n+1}{n}}.
\end{align*}
Recall that $x$ is related to $\tau_0$ via \eqref{eq:horn t}. After identifying $\tau$ and $\tau_0$ via $\Psi$, we can push forward the function $x$ to $x\circ\Psi^{-1}$ defined on $\{T_0<\tau<R\}\subset X$. We set
\begin{align*}
    x_R=t_{\epsilon_R}^{-1}\circ\tau\quad \text{on }M_R.
\end{align*}
Note that on $M_R\setminus K$, we have $\tau=\tau_0\circ\Psi^{-1}=t_{\epsilon_R}(x\circ\Psi^{-1})$, hence $x_R$ smoothly extends $x\circ\Psi^{-1}$ to the entire $M_R$. We use the same notation $\psi_{\mH,\epsilon_R}$ for the resulting smooth function
\begin{align*}
    \psi_{\mH,\epsilon_R}
    =\frac{1}{n+1}\log\left(\frac{x_R^{n+1}+\epsilon_R^n}{\epsilon_R^n}\right)
    \quad \text{on }M_R.
\end{align*}

Choose a smooth cutoff function $\chi\in C^\infty(\mathbb{R})$ such that $0\leq \chi\leq 1$, $\chi=1$ on $(-\infty,1]$, and $\chi=0$ on $[2,\infty)$. For convenience, we further assume that $\chi=1$ on $(-\infty,1.1]$ and $\chi=0$ on $[1.9,\infty)$. Fix a constant $\alpha\in (0,1)$.
Then we define
\begin{align*}
    \psi_R=\chi(\tau/R^\alpha) n^{1/n}\epsilon_R\psi_{\TY}+(1-\chi(\tau/R^\alpha))\psi_{\mH,\epsilon_R},
\end{align*}
which is defined on $M_R$, and
\begin{align*}
    \psi_R^0=\chi(\tau/R^\alpha)n^{1/n} \epsilon_R\psi_{\Cal}+(1-\chi(\tau/R^\alpha))\psi_{\mH,\epsilon_R},
\end{align*}
which is defined on $M_R\setminus K$.
It follows that
\begin{align*}
    \psi_R=
    \begin{cases}
        n^{1/n}\epsilon_R \psi_{\TY},  &  \tau < R^{\alpha},\\
        \psi_{\mH,\epsilon_R},  & \tau > 2 R^{\alpha}.
    \end{cases}
\end{align*}
We will refer to the region
\begin{align*}
    \mathcal{A}_R:=\{R^{\alpha}<\tau<2R^{\alpha}\}
\end{align*}
as the \emph{damage zone}. For $R\gg 1$, the damage zone lies in $X\setminus K$. 

We can push forward the complex structure $J_0$ on $\mathcal{C}$ to the end $X\setminus K$ via $\Psi$, which we still denote by $J_0$. 
Let 
\begin{align*}
    \omega_R=dd^c_J \psi_R\quad \text{on }M_R, \qquad 
    \omega_R^0 =dd^c_{J_0}\psi_R^0 \quad \text{on }M_R\setminus K.
\end{align*}
The potential $\psi_R$ and the form $\omega_R$ will be our approximations to $\psi_{\CY,R}$ and $\omega_{\CY,R}$, respectively.

\subsection{The regularity and radial scales}

We introduce two scale functions that will be used throughout the local analysis. Without loss of generality, we always assume $\epsilon_R<1$.

\begin{definition}
\label{d:scales}
The \emph{regularity scale} and \emph{radial scale} are defined by
\begin{align*}
    r_R
    :=\left(\frac{x_R}{1+x_R}\right)^{1/2},\qquad \ell_R
    :=\left(\frac{x_R^{n+1}}
    {x_R^{n+1}+\epsilon_R^n}\right)^{1/2},
\end{align*}
respectively.  Equivalently,
\begin{align*}
    r_R
    \asymp \min\{x_R^{1/2},1\},\qquad \ell_R
    \asymp
    \min\left\{
    \epsilon_R^{-n/2}x_R^{(n+1)/2},1
    \right\}.
\end{align*}
\end{definition}

We will show later that $\omega_R$ is a K\"ahler form for $R$ sufficiently large. We will also show that, near each point $p\in M_R$, the curvature scale of the metric $g_R$ associated with $\omega_R$ and $J$ is bounded below by $r_R(p)$. Also, outside a fixed compact set, the coefficients of $\Delta_{\omega_R^0}$ acting on functions of $\tau$ are controlled at the scale $\ell_R(p)$.

Since $\tau>\frac12$ on $X$, we have 
\begin{align*}
    x_R>\epsilon_R
    \,\,\text{on }M_R.
\end{align*}
Indeed, $t_{\epsilon_R}$ is strictly increasing and $t_{\epsilon_R}(\epsilon_R)<\frac1n\leq\frac12<\tau$, so $x_R=t_{\epsilon_R}^{-1}(\tau)>\epsilon_R$. Consequently,
\begin{align*}
   \sqrt{\frac{\epsilon_R}{2}}< r_R\leq \ell_R
\end{align*}
on $M_R$.

We next describe these scales in terms of the Calabi radial coordinate $\tau$. Set
\begin{align}
\label{e:ydef}
    y_R:=\epsilon_R^{-n/(n+1)}x_R=\frac{R}{c_n}x_R.
\end{align}
Then the relation $\tau=t_{\epsilon_R}(x_R)$ becomes
\begin{align}
\label{e:tauy}
    \frac{\tau}{R}
    =\frac{1}{c_n}\int_0^{y_R}
    \frac{u^{n-1}}{1+u^{n+1}}\,du.
\end{align}

\begin{lemma}\label{l:scales} On the region $\{y_R\leq1\}$, we have
\begin{align}
\label{e:xyest}
    \frac{\tau}{R}\asymp y_R^n,\qquad
     x_R\asymp\epsilon_R\tau^{1/n},
\end{align}
and consequently
\begin{align}
\label{e:rlest}
    r_R
    \asymp\epsilon_R^{1/2}\tau^{1/(2n)},\qquad
     \ell_R
    \asymp\epsilon_R^{1/2}\tau^{(n+1)/(2n)}.
\end{align}
In particular, the same estimates hold on the damage zone
\begin{align*}
\mathcal A_R=\{R^\alpha<\tau<2R^\alpha\}.
\end{align*}
\end{lemma}

\begin{proof}
For $y_R\leq1$, the integrand in \eqref{e:tauy} is comparable to $u^{n-1}$, which gives the first estimate in \eqref{e:xyest}. The second follows from \eqref{e:ydef}. Substituting \eqref{e:xyest} into the definitions of $r_R$ and $\ell_R$ gives \eqref{e:rlest}. 
\end{proof}

\subsection{Some estimates}
\label{ss:est}
We now compare the negative K\"ahler--Einstein horn metric, the Ricci-flat Calabi metric, and the Tian--Yau metric on the damage zone. Let $P\subset L$ be the unit circle bundle of $h_0$. We use the model coordinates $(\tau,\xi)\in(T_0,\infty)\times P$ on $X\setminus K$ given by $(\tau,\xi)\mapsto\Psi(e^{-\tau/2}\xi)$. For fixed $\tau$, this is fiberwise scaling by $e^{-\tau/2}$ followed by $\Psi$. Define the vector field $\partial_\tau$ by
\begin{align}
\label{e:partialtau}
    (\partial_\tau u)(\tau,\xi)=\left.\frac{d}{dt}\right|_{t=0}u(\tau+t,\xi),\qquad u\in C^\infty((T_0,\infty)\times P).
\end{align} On $\{T_0<\tau<R\}$, denote the pushforwards of $\bm g_{\mH,\epsilon_R}$ and $\bm g_{\Cal}$ by $g_{\mH,\epsilon_R}$ and $g_{\Cal}$, respectively. Recall that
\begin{align*}
    \mathcal A_R=\{R^\alpha<\tau<2R^\alpha\}.
\end{align*}
For $R\gg1$, this region is contained in $X\setminus K$.
In terms of $y_R=\epsilon_R^{-n/(n+1)}x_R$, we also need estimates in the region
\begin{align*}
    \mathcal B_R
    =\{ \tau>T_0,\ R^{-1/n}<y_R<1\}.
\end{align*}
From~\eqref{e:xyest}, on $\mathcal B_R$ we have
\begin{align*}
    y_R
    &\asymp \left(\frac{\tau}{R}\right)^{1/n}.
\end{align*}
In particular, $y_R\to0$ uniformly on the damage zone $\mathcal{A}_R \subset \mathcal{B}_R$.

Let $\pi:\mathcal C\to E$ be the model bundle projection and write $\eta_0=d_{J_0}^c\tau$. With the horizontal tensor transported by $\Psi$, the two model metrics take the form
\begin{align*}
    g_{\mH,\epsilon_R}
    &=x_R(\pi\circ\Psi^{-1})^*g_E+\frac{\epsilon_R^n}{2}x_R^{1-n}(1+y_R^{n+1})(d\tau^2+4\eta_0^2),\\
    n^{1/n}\epsilon_Rg_{\Cal}
    &=n^{1/n}\epsilon_R\tau^{1/n}(\pi\circ\Psi^{-1})^*g_E+\frac{n^{1/n}\epsilon_R}{2n}\tau^{(1-n)/n}(d\tau^2+4\eta_0^2).
\end{align*}
By \eqref{e:tauy}, as $y_R\to0$,
\begin{align*}
    \frac{\tau}{R}
    &=\frac{1}{c_n}\int_0^{y_R}\frac{u^{n-1}}{1+u^{n+1}}du
    =\frac{1}{c_n}\left(\frac{y_R^n}{n}-\frac{y_R^{2n+1}}{2n+1}+O(y_R^{3n+2})\right).
\end{align*}
Using $\epsilon_R=(c_n/R)^{(n+1)/n}$, the corresponding potentials satisfy
\begin{align}
\label{e:pot1}
    \psi_{\mH,\epsilon_R}  & =\frac{1}{n+1}\log(1+y_R^{n+1})
=\frac{y_R^{n+1}}{n+1}-\frac{y_R^{2n+2}}{2(n+1)}+O(y_R^{3n+3}),\\
\label{e:pot2}
    n^{1/n}\epsilon_R\psi_{\Cal}
    &=\frac{n^{1+1/n}\epsilon_R}{n+1}\tau^{(n+1)/n}
=\frac{y_R^{n+1}}{n+1}-\frac{y_R^{2n+2}}{2n+1}+O(y_R^{3n+3}).
\end{align}
Subtracting gives
\begin{align*}
    \psi_{\mH,\epsilon_R}-n^{1/n}\epsilon_R\psi_{\Cal}
    =\frac{y_R^{2n+2}}{2(n+1)(2n+1)}+O(y_R^{3n+3}).
\end{align*}
The following proposition gives the corresponding covariant derivative estimates.
\begin{proposition}
\label{p:horncmp}
There is a constant $C$, independent of $R$, such that on $\mathcal B_R$,
\begin{align}
\label{e:potest}
    \left|\nabla_{g_{\mH,\epsilon_R}}^k
    (\psi_{\mH,\epsilon_R}-n^{1/n}\epsilon_R\psi_{\Cal})\right|_{g_{\mH,\epsilon_R}}
    \leq C y_R^{(2-k/2)(n+1)},\qquad 0\leq k\leq4.
\end{align}
Consequently, for $0\leq k\leq2$,
\begin{align*}
    \left|\nabla_{g_{\mH,\epsilon_R}}^k
    (g_{\mH,\epsilon_R}-n^{1/n}\epsilon_Rg_{\Cal})\right|_{g_{\mH,\epsilon_R}}
    \leq C y_R^{(1-k/2)(n+1)}.
\end{align*}
The same estimate holds for the difference of the corresponding K\"ahler forms.
\end{proposition}
\begin{proof}
We may pull back all computations to the model by $\Psi$. Let $F(y_R)=\psi_{\mH,\epsilon_R}-n^{1/n}\epsilon_R\psi_{\Cal}$. From the integral formula \eqref{e:tauy} for $\tau$ and the formulas \eqref{e:pot1} and \eqref{e:pot2} for the potentials, we see that $F(y_R)$ is $y_R^{2n+2}$ times a smooth function of $y_R^{n+1}$ on $[0,1]$, independent of $R$. It follows that
\begin{align*}
    |(y_R\partial_{y_R})^jF(y_R)|\leq C y_R^{2n+2},\qquad 0\leq j\leq4.
\end{align*}
Let $\nu_R=dx_R/\sqrt{2\dot x_R}$ be the unit radial one-form. Then a direct computation from \eqref{eq:horn metric} shows that
\begin{align*}
    dF(y_R)&=\frac{\sqrt2}{\ell_R}(y_R\partial_{y_R}F(y_R))\nu_R,\\
    \nabla_{g_{\mH,\epsilon_R}}\nu_R
    &=\frac{1}{\sqrt2\ell_R}\left(g_{\mH,\epsilon_R}-\nu_R^2+\frac{y_R^{n+1}-n}{1+y_R^{n+1}}(\nu_R\circ J_0)^2\right).
\end{align*}
Note that $g_{\mH,\epsilon_R}$ and $J_0$ are parallel and $\ell_R\asymp y_R^{(n+1)/2}$, so each of the first four covariant derivatives contributes at most a factor $y_R^{-(n+1)/2}$, and \eqref{e:potest} follows. Moreover, both model metrics are K\"ahler with respect to $J_0$, and their potentials differ by $F$. Hence
\begin{align*}
    g_{\mH,\epsilon_R}-n^{1/n}\epsilon_Rg_{\Cal}
    =\frac12\left(\nabla_{g_{\mH,\epsilon_R}}^2F
    +\nabla_{g_{\mH,\epsilon_R}}^2F(J_0\cdot,J_0\cdot)\right).
\end{align*}
The remaining estimates then follow, since $J_0$ is parallel.
\end{proof}

We denote the rescaled metrics by
\begin{align*}
    \widehat\omega_R=n^{1/n}\epsilon_R\omega_{\TY},\qquad
    \widehat g_R=n^{1/n}\epsilon_Rg_{\TY}.
\end{align*}
The Tian--Yau asymptotics and constant rescaling give, for $0\leq j\leq4$ and some $\delta>0$,
\begin{align*}
    \left|\nabla_{\widehat g_R}^j
    \left(n^{1/n}\epsilon_R(\psi_{\Cal}-\psi_{\TY})\right)\right|_{\widehat g_R}
    \leq C\epsilon_R^{1-j/2}e^{-\delta\tau^{1/2}}.
\end{align*}
Note that, on the damage zone $\mathcal A_R$, we have $\tau\asymp R^\alpha$, so powers of $R$ can be absorbed by decreasing $\delta$. We next obtain the following comparison.
\begin{proposition}
\label{p:dzomega}
There is a constant $C$, independent of $R$, such that, for all sufficiently large $R$, on the damage zone $\mathcal A_R$,
\begin{align}
\label{e:omclose}
    \ell_R^k\left|\nabla_{\widehat g_R}^k(\omega_R-\widehat\omega_R)\right|_{\widehat g_R}
    \leq C y_R^{n+1},
\end{align}
for $0 \leq k \leq 2$. In particular, $\omega_R$ is K\"ahler and is uniformly equivalent to $\widehat\omega_R$ on $\mathcal A_R$. Moreover, the same estimate holds for the associated metric difference $g_R-\widehat g_R$.
\end{proposition}
\begin{proof}
Letting $\chi_R=\chi(\tau/R^\alpha)$, by definition we have
\begin{align*}
 \psi_R-n^{1/n}\epsilon_R\psi_{\TY} =(1-\chi_R)(\psi_{\mH,\epsilon_R}-n^{1/n}\epsilon_R\psi_{\Cal}) +(1-\chi_R)n^{1/n}\epsilon_R(\psi_{\Cal}-\psi_{\TY}).
\end{align*}
Using the same radial differentiation argument as in the proof of Proposition~\ref{p:horncmp}, now applied to the Calabi metric, and then transferring it to $g_{\TY}$, we obtain
\begin{align*}
    \ell_R^j|\nabla_{\widehat g_R}^j\tau|_{\widehat g_R}\leq C\tau,
\end{align*}
for $1 \leq j \leq 4$. The expansion of the potential and the estimate $|\partial_\tau^j\chi_R|\leq C\tau^{-j}$ then yield
\begin{align*}
 \ell_R^j\left|\nabla_{\widehat g_R}^j (\psi_R-n^{1/n}\epsilon_R\psi_{\TY})\right|_{\widehat g_R} \leq C\left(y_R^{2n+2}+\epsilon_Re^{-\delta\tau^{1/2}}\right) \leq C y_R^{2n+2},
\end{align*}
for  $0\leq j \leq 4$. Note the last inequality uses that $\tau\asymp R^\alpha$ and $y_R\asymp R^{(\alpha-1)/n}$. Since $\widehat g_R$ is K\"ahler with respect to $J$, taking $j=k+2$ and using $\ell_R^2\asymp y_R^{n+1}$ proves~\eqref{e:omclose}. The case $k=0$ proves the claimed positivity and uniform equivalence. Finally, the claimed metric estimate follows from $g_R-\widehat g_R=(\omega_R-\widehat\omega_R)(\cdot,J\cdot)$ and $\nabla_{\widehat g_R}J=0$.
\end{proof}

\begin{lemma}\label{l:kahler} For all sufficiently large $R$, the forms $\omega_R=dd_J^c\psi_R$ on $M_R$ and $\omega_R^0=dd_{J_0}^c\psi_R^0$ on $M_R\setminus K$ are K\"ahler with respect to $J$ and $J_0$, respectively.
\end{lemma}
\begin{proof}
Both forms are closed and real of type $(1,1)$ with respect to their corresponding complex structures, so we only need to prove positivity. We take $R$ large enough that $K\subset\{\tau<R^\alpha\}$.

On the inner region $\{\tau\leq R^\alpha\}$, we have
\begin{align*}
\omega_R=n^{1/n}\epsilon_R\omega_{\TY},\qquad
\omega_R^0=n^{1/n}\epsilon_Rdd_{J_0}^c\psi_{\Cal},
\end{align*}
where the second identity is understood on $M_R\setminus K$. They are positive multiples of the Tian--Yau form and of the pushforward of the Calabi form under $\Psi$, respectively.

On the damage zone $\mathcal A_R$, the positivity of $\omega_R$ follows from Proposition~\ref{p:dzomega}. To see positivity for $\omega_R^0$, using $\chi_R=\chi(\tau/R^\alpha)$, we have
\begin{align*}
\omega_R^0-n^{1/n}\epsilon_Rdd_{J_0}^c\psi_{\Cal}
=dd_{J_0}^c\left((1-\chi_R)(\psi_{\mH,\epsilon_R}-n^{1/n}\epsilon_R\psi_{\Cal})\right).
\end{align*}
Applying the same cutoff estimates as used in the proof of Proposition~\ref{p:dzomega} to $J_0$ and $n^{1/n}\epsilon_Rg_{\Cal}$ yields 
\begin{align*}
\left|\omega_R^0-n^{1/n}\epsilon_Rdd_{J_0}^c\psi_{\Cal}\right|_{n^{1/n}\epsilon_Rg_{\Cal}} \leq Cy_R^{n+1}.
\end{align*}
Since $y_R\to 0$ uniformly on $\mathcal A_R$, this proves the claimed positivity of $\omega_R^0$ for sufficiently large $R$.

On $\{2R^\alpha\leq\tau<R\}$, the form $\omega_R^0$ is the pushforward of the negative K\"ahler--Einstein Calabi model form $\bm{\omega_{\mH,\epsilon_R}}$. We have
\begin{align*}
   \bm{\omega_{\mH,\epsilon_R}}=dd_{J_0}^c\bm{\psi_{\mH,\epsilon_R}}.
\end{align*}
Since $\bm{\psi_{\mH,\epsilon_R}}$ is a function of $\tau_0$, we have
\begin{align*}
   \bm{\omega_{\mH,\epsilon_R}}
   =\bm{\psi_{\mH,\epsilon_R}}'dd^c_{J_0}\tau_0
   +\bm{\psi_{\mH,\epsilon_R}}''d\tau_0\wedge d^c_{J_0}\tau_0,
\end{align*}
which is clearly positive, so the pushforward $\omega_R^0$ is also positive.
Next, since $\psi_R=\psi_R(\tau)$ is a function of $\tau$, we have
\begin{align}
\label{e:omRpsi}
    \omega_R=dd_J^c\psi_R
    =\psi_R'dd_J^c\tau+\psi_R''d\tau\wedge d_J^c\tau.
\end{align}
The pushforward of \eqref{e:xtau0} is
\begin{align*}
    x_R(\tau)=\psi_R'(\tau).
\end{align*}
Using \eqref{e:ddctau}, \eqref{e:omRpsi} becomes
\begin{align}
\label{e:omegaR}
    \omega_R=x_R\omega_M+\dot x_R\,d\tau\wedge d_J^c\tau.
\end{align}
Also, the pushforward of \eqref{e:xprime} is
\begin{align*}
    \dot x_R=\frac{x_R^{n+1}+\epsilon_R^n}{x_R^{n-1}}>0.
\end{align*}
Since $x_R>0$, $\omega_M$ is positive, and $d\tau\wedge d_J^c\tau$ is semipositive with respect to $J$, the form $\omega_R$ is positive on this region as well. This proves the lemma.
\end{proof}

\section{Curvature estimates and pointed limits}
\label{s:curv}

We henceforth denote by $g_R$ the Riemannian metric associated with $\omega_R$, and by $g_R^0$ the metric associated with $(\omega_R^0,J_0)$ on $M_R\setminus K$. Write $g_M=\omega_M(\cdot,J\cdot)$. The potential $\psi_R$ and the metric $g_R$ will serve as our approximations to $\psi_{\CY,R}$ and $g_{\CY,R}$, respectively. Note that on $\{\tau>2R^\alpha\}$,
\begin{align}
\label{e:gR0form}
    g_R^0
    &=x_R g_E+\frac{\dot x_R}{2}\,d\tau^2
      +2\dot x_R(d_{J_0}^c\tau)^2 =x_R g_E
      +\frac{x_R^{n-1}}{2(x_R^{n+1}+\epsilon_R^n)}\,dx_R^2
      +2\frac{x_R^{n+1}+\epsilon_R^n}{x_R^{n-1}}
      (d_{J_0}^c\tau)^2,\\
\label{e:gRform}
    g_R
    &=x_R g_M+\frac{\dot x_R}{2}\,d\tau^2
      +2\dot x_R(d_J^c\tau)^2 =x_R g_M
      +\frac{x_R^{n-1}}{2(x_R^{n+1}+\epsilon_R^n)}\,dx_R^2
      +2\frac{x_R^{n+1}+\epsilon_R^n}{x_R^{n-1}}
      (d_J^c\tau)^2.
\end{align}
We next compare $g_R$ with the model metric on bounded $x_R$-regions. In the following lemma, write $\nabla^0=\nabla_{g_R^0}$ for the Levi-Civita connection of $g_R^0$. 
\begin{lemma}
\label{l:modcmp}
For every fixed $A>0$, there are constants $C_A,\delta>0$, independent of $R$, such that on $\{R^\alpha<\tau<R,\ x_R\leq A\}$,
\begin{align}
\label{e:modcmp}
    r_R^k\left(\left|(\nabla^0)^k(\omega_R-\omega_R^0)\right|_{g_R^0}
    +\left|(\nabla^0)^k(g_R-g_R^0)\right|_{g_R^0}\right)
    \leq C_Ae^{-\delta\tau^{1/2}},\quad 0\leq k\leq2.
\end{align}
In particular, $g_R$ and $g_R^0$ are uniformly equivalent on this region for all sufficiently large $R$.
\end{lemma}

\begin{proof}
Set $B=J-J_0$ and $v_R=\psi_R-\psi_R^0=n^{1/n}\epsilon_R\chi_R(\psi_{\TY}-\psi_{\Cal})$. Since $d_J^cf=-\frac12df\circ J$,
\begin{align}
\label{e:ddcdif}
    \omega_R-\omega_R^0
    =dd_J^cv_R-\frac12d(d\psi_R^0\circ B).
\end{align}
Use the fixed cylindrical metric
\begin{align*}
    g_{\mathrm{cyl}}=(\pi\circ\Psi^{-1})^*g_E+\frac12d\tau^2+2\eta_0^2.
\end{align*}
Changing from the Calabi metric to $g_{\mathrm{cyl}}$ introduces only polynomial factors in $\tau$. Theorem~\ref{t:TY} therefore gives
\begin{align*}
    \sum_{j=0}^3|\nabla_{g_{\mathrm{cyl}}}^jB|_{g_{\mathrm{cyl}}}
    +\sum_{j=0}^4|\nabla_{g_{\mathrm{cyl}}}^j(\psi_{\TY}-\psi_{\Cal})|_{g_{\mathrm{cyl}}}
    \leq Ce^{-\delta_1\tau^{1/2}}.
\end{align*}
On the horn region,
\begin{align}
\label{e:xRprime}
    \dot x_R=x_R^2+\epsilon_R^n x_R^{1-n},\qquad
    c_n^2R^{-2}\leq\dot x_R\leq C_A.
\end{align}
On the damage zone, $g_R^0\asymp\epsilon_Rg_{\Cal}$. Thus throughout the region under consideration,
\begin{align*}
    c_AR^{-2}g_{\mathrm{cyl}}\leq g_R^0\leq C_Ag_{\mathrm{cyl}}.
\end{align*}
From the explicit potentials and cutoff, the required derivatives of $g_R^0$, its inverse, and $d\psi_R^0$ in cylindrical coordinates are bounded by powers of $R$. Therefore, applying the product rule to~\eqref{e:ddcdif} and changing connections, we get
\begin{align*}
    \left|(\nabla^0)^k(\omega_R-\omega_R^0)\right|_{g_R^0}
    +\left|(\nabla^0)^kB\right|_{g_R^0}
    \leq C_AR^Ne^{-\delta_1\tau^{1/2}},\qquad 0\leq k\leq2.
\end{align*}
Since $\tau>R^\alpha$, the polynomial factor can be absorbed by decreasing $\delta_1$. To obtain the metric estimate, we differentiate
\begin{align*}
    g_R-g_R^0=(\omega_R-\omega_R^0)(\cdot,J\cdot)+\omega_R^0(\cdot,B\cdot).
\end{align*}
Uniform equivalence follows from the case $k=0$.
\end{proof}

We next describe $g_R$ near its ACH boundary. Let $\theta=d_J^c\tau$.

\begin{lemma}\label{l:ACH} Put $s=R-\tau$. Let $\eta_R=\theta|_{\partial M_R}$ and let $h_R$ be its Levi metric on $\ker\eta_R$, extended by zero in the Reeb direction.
Then
\begin{align*}
    \eta_R\rightarrow\eta_0,\qquad h_R\rightarrow\pi^*g_E
    \quad\text{in }C^\infty(P)\quad\text{as }R\rightarrow\infty.
\end{align*}
Pull back $\eta_R$ and $h_R$ to the collar by the projection onto $\partial M_R$ along the flow of $Z=\nabla_{g_M}\tau/|d\tau|_{g_M}^2$, and set
\begin{align*}
    g_R^{\mathrm{ACH}}=\frac{ds^2}{2s^2}+\frac{h_R}{s}+\frac{2\eta_R^2}{s^2}.
\end{align*}
There are $s_0>0$ and $C_k$ independent of $R$ such that, for every sufficiently large $R$ and every $k\geq0$,
\begin{align}\label{e:uniformACH}
    |\nabla_{g_R^{\mathrm{ACH}}}^k(g_R-g_R^{\mathrm{ACH}})|_{g_R^{\mathrm{ACH}}}
    \leq C_k s,\qquad 0<s<s_0.
\end{align}
\end{lemma}

\begin{proof}
In the collar coordinates, the metric takes the form
\begin{align}
\label{e:achmet}
    g_R=\frac{1+sA(s)}{2s^2}\,ds^2+\frac{h_R+sK(s)}{s}
          +\frac{2(1+sB(s))}{s^2}\,\eta_R^2,
\end{align}
where, for each $s$, $A(s),B(s)$ are functions on $P$ and $K(s)$ is a symmetric $2$-tensor on $P$. We claim that, with respect to a fixed metric on $P$, all mixed derivatives $\partial_s^j\nabla_P^\ell$ of these coefficients are bounded on $0\leq s<s_0$ by constants independent of $R$. To see this, note first that by \eqref{e:xRprime}, $q=1/x_R$ satisfies $dq/ds=1+\epsilon_R^n q^{n+1}$ and $q(0)=0$. On a common interval about $s=0$, the solution depends smoothly on $s$ and on the parameter $\epsilon_R^n\in[0,1]$. Since $q/s=\int_0^1 q'(ts)\,dt$ extends to $1$ at $s=0$, both $sx_R=s/q$ and $s^2\dot x_R=(s/q)^2 q'(s)$ extend smoothly to $s=0$ with value $1$, and for each $j\geq0$ their $j$th $s$-derivatives are bounded on $[0,s_0]$ by a constant $C_j$ independent of $R$.

Let $T=2JZ$ be the slice Reeb field, and let $\gamma_H$ denote $g_M|_{\ker d\tau\cap\ker\theta}$ extended to annihilate $Z,T$. By Theorem~\ref{t:TY}, for fixed $s_0>0$ and every $k\geq0$, we have in the model coordinates as $R\to\infty$
\begin{align}
\label{e:cylconv}
    \|J-J_0\|_{C^k([R-s_0,R]\times P,\,g_{\mathrm{cyl}})}
    +\|\theta-\eta_0\|_{C^k([R-s_0,R]\times P,\,g_{\mathrm{cyl}})}
    \to 0.
\end{align}
Here we used the metric comparison in the proof of Lemma~\ref{l:modcmp} and the identity $\theta-\eta_0=-\frac12d\tau\circ(J-J_0)$. On $\partial M_R$, since $\eta_R\to\eta_0$ in $C^\infty(P)$ and $\eta_0$ is contact, the Reeb fields converge to the Reeb field of $\eta_0$. Since $h_R=d\eta_R(\cdot,J\cdot)$ on $\ker\eta_R$ and annihilates the Reeb field, it converges to $\pi^*g_E$ in $C^\infty(P)$. Because $\eta_0$ is contact, $T$ has uniform bounds of every order, and so do $Z=-JT/2$, $a=d\theta(Z,T)/2=|d\tau|_{g_M}^{-2}$ and $\gamma_H$. Moreover, these bounds persist under the flow of $Z$ for bounded time. Using $\partial_s=-Z$ and $\mathcal L_Z\theta=2a\theta$, we get
\begin{align*}
    \theta(s)=\exp\left(-2\int_0^s a(u,\cdot)\,du\right)\eta_R.
\end{align*}
Since $\gamma_H(0)=h_R$, integrating in $s$ gives $C^k$ bounds for $(\gamma_H(s)-h_R)/s$ on $[0,s_0)\times P$, independent of $R$ for each $k\geq0$. Writing \eqref{e:gRform} as $g_R=x_R\gamma_H+(\dot x_R+2ax_R)(ds^2/2+2\theta^2)$ and substituting, we obtain \eqref{e:achmet}.

When $k=0$, estimate~\eqref{e:uniformACH} follows directly from \eqref{e:achmet} and the uniform bounds on $A(s)$, $B(s)$, $K(s)$. When $k\geq1$, we use a dilation argument. At $s=\lambda^2$, we center boundary coordinates $(\mathbf y,t)$ so that $\eta_R(0)=dt$ and $\partial_t|_0=T$, by a bounded linear change in a fixed finite atlas of $P$. Set
\begin{align*}
    \Phi_\lambda(v,\mathbf y,t)=(\lambda^2v,\lambda \mathbf y,\lambda^2t).
\end{align*}
Since the $d\mathbf y$-coefficients of $\eta_R$ vanish at the center, the coefficients of $\Phi_\lambda^*\eta_R$ in the coordinates $(v,\mathbf y,t)$ have $C^k$ norms at most $C\lambda^2$ near $(1,0,0)$. The same bound holds for the pullbacks of the tangential two-tensors $h_R$ and $K(s)$, so $\Phi_\lambda^*g_R^{\mathrm{ACH}}$ has bounded $C^k$ coefficients near $(1,0,0)$, and by uniform positivity of the Levi metric its coefficient matrix is bounded above and below by constant multiples of the identity there. Equation~\eqref{e:achmet} now shows that the coefficients of $\Phi_\lambda^*(g_R-g_R^{\mathrm{ACH}})$ also have $C^k$ norms at most $C\lambda^2$ near $(1,0,0)$, which proves~\eqref{e:uniformACH} since $s=\lambda^2$ at the chosen point.
\end{proof}

On the collar of Lemma~\ref{l:ACH} we have two coordinate systems, namely the model coordinates $(\tau,\xi)$ and the flow coordinates $(s,q)$, where $q$ is the boundary point transported along $Z$. In both of them, the slices are the level sets of $\tau$. However, for the model metric $g_R^0$ the curves of constant $\xi$ are orthogonal to the level sets, whereas for $g_R$ it is the flow lines of $Z$ that are orthogonal to them. These curves need not coincide, and the radial vector fields $\partial_\tau$ and $Z$ differ by a vector field tangent to the level sets. We prove the following.

\begin{lemma}
\label{l:modelflow}
Let $W=\partial_\tau$ be the vector field defined in \eqref{e:partialtau}, and put $s=R-\tau$. On the collar of Lemma~\ref{l:ACH}, the vector field $sW$, the $1$-form $d\tau/s$, and the functions $s^2\dot x_R$ and $(s^2\dot x_R)^{-1}$ are bounded in $C^2(g_R)$ by constants independent of $R$.
\end{lemma}
\begin{proof}
On each level set $\Sigma$ of $\tau$, we let $T$ be the Reeb field of $\theta|_{\Sigma}$ and choose a local frame $\{H_j\}$ of $\ker(\theta|_{\Sigma})$ orthonormal for $d\theta(\cdot,J\cdot)$. By \eqref{e:cylconv}, we may choose the $H_j$ with uniformly bounded derivatives in $(\tau,\xi)$, and the same bounds hold for $T$ and $g_M=d\theta(\cdot,J\cdot)$.

Let $N=W-\theta(W)T$, so that $d\tau(N)=1$ and $\theta(N)=0$. In the frame $sN,\sqrt{s}H_j,sT$, formula~\eqref{e:gRform} shows that the metric matrix is
\begin{align*}
    \operatorname{diag}\bigl(s^2\dot x_R/2,\,sx_R I,\,2s^2\dot x_R\bigr)+O(\sqrt{s}).
\end{align*}
Here the error consists of the entries of $x_Rg_M$ with at least one $sN$ or $sT$ factor. By the proof of Lemma~\ref{l:ACH}, both $sx_R$ and $s^2\dot x_R$ are uniformly positive with bounded $s$-derivatives. Therefore, after taking the collar sufficiently small, the metric matrix is bounded above and below by constant multiples of the identity, with constants independent of $R$, and its entries have bounded frame derivatives through order two. The bracket coefficients and their first frame derivatives are also bounded, because $N(s)=-1$, $H_j(s)=T(s)=0$, and $[\sqrt{s}H_i,\sqrt{s}H_j]=s[H_i,H_j]$. By the Koszul formula, the vector fields $sN,\sqrt{s}H_j,sT$ and the dual $1$-forms are then bounded in $C^2(g_R)$. Since $d\tau(N)=1$ and $H_j,T$ are tangent to the level sets of $\tau$, the $1$-form $d\tau/s$ is exactly the one dual to $sN$. Moreover, $sW=sN+\theta(W)\,sT$, and $\theta(W)$ has bounded derivatives through order two by \eqref{e:cylconv}. Finally, $s^2\dot x_R$ is a function of $s$ with bounded $s$-derivatives and a positive lower bound. For a function of $s$, the frame derivative along $sN$ is $-s\,d/ds$, while those along $\sqrt{s}H_j$ and $sT$ vanish. Hence $s^2\dot x_R$ and its reciprocal are bounded in $C^2(g_R)$.
\end{proof}

\subsection{Curvature estimates}
We can now show that the curvature of $g_R$ is controlled at the scale $r_R$.
\begin{lemma}
\label{l:curv}
There is a constant $C$, independent of $R$, such that
\begin{align*}
    r_R^2|\Rm_{g_R}|_{g_R}\leq C
\end{align*}
throughout $M_R$. Moreover,
\begin{align}
\label{rcompare}
    C^{-1}r_R(p)\leq r_R(q)\leq Cr_R(p),
    \qquad q\in B_{2r_R(p)}^{g_R}(p).
\end{align}
Consequently, the balls $(B_{2r_R(p)}^{g_R}(p),r_R(p)^{-2}g_R)$ have uniformly bounded curvature.
\end{lemma}
\begin{proof}
For the explicit Calabi and horn metrics, we have
\begin{align*}
    |\Rm_{g_{\Cal}}|_{g_{\Cal}}\leq C\tau^{-1/n},\qquad |\Rm_{g_{\mH,\epsilon_R}}|_{g_{\mH,\epsilon_R}}
    \leq C_Ax_R^{-1},\qquad \epsilon_R\leq x_R\leq A.
\end{align*}
Indeed, for the horn metric these bounds follow from the Koszul and curvature formulas in the natural orthonormal frame (horizontal, radial, and circle directions), using~\eqref{e:xRprime}. The same argument applies to the Calabi metric, with $x_R$ replaced by $\tau^{1/n}$. As $g_{\TY}$ is asymptotic to the Calabi model metric, it follows that
\begin{align*}
    |\Rm_{g_{\TY}}|_{g_{\TY}}\leq C\tau^{-1/n}
\end{align*}
throughout $X$.

On $\{\tau\leq2R^\alpha\}$ we have $r_R\asymp\epsilon_R^{1/2}\tau^{1/(2n)}$, so the required curvature bound for $\widehat g_R$ follows by scaling. Since Proposition~\ref{p:dzomega} controls $g_R-\widehat g_R$ through two derivatives at scale $r_R$, this bound transfers to $g_R$. On $\{\tau\geq2R^\alpha,\ x_R\leq A\}$, the same conclusion follows from the horn bound and Lemma~\ref{l:modcmp}. For $A$ sufficiently large, Lemma~\ref{l:ACH} gives $|\Rm_{g_R}|_{g_R}\leq C$ on $\{x_R\geq A\}$, where $r_R\asymp1$.

We next prove the comparison of scales on balls. On $\{\tau\leq2R^\alpha\}$, the Tian--Yau comparison and the formulas for $x_R$ give
\begin{align*}
|d\tau|_{g_R}\leq C\epsilon_R^{-1/2}\tau^{(n-1)/(2n)},\qquad
\dot x_R\leq C\epsilon_R\tau^{(1-n)/n}.
\end{align*}
Together with $x_R\asymp\epsilon_R\tau^{1/n}$, these imply
\begin{align*}
|dr_R|_{g_R}
=\frac{\dot x_R}{2x_R^{1/2}(1+x_R)^{3/2}}|d\tau|_{g_R}
\leq C\tau^{-1/2}.
\end{align*}
On $\{\tau\geq2R^\alpha\}$, formula~\eqref{e:gRform} gives $|d\tau|_{g_R}^2\leq2/\dot x_R$, and hence
\begin{align*}
|dr_R|_{g_R}^2
\leq\frac{x_R+\epsilon_R^n x_R^{-n}}{2(1+x_R)^3}
\leq\frac{2}{27}+\frac{1}{2n\tau}.
\end{align*}
Here we used $\tau=t_{\epsilon_R}(x_R)\leq x_R^n/(n\epsilon_R^n)$. We may therefore fix $\tau_*>1$, independent of $R$, such that $|dr_R|_{g_R}\leq1/3$ on $\{\tau\geq\tau_*\}$ for all sufficiently large $R$.

Regard $r_R$ as a function of $\tau$ and set $\widetilde r_R=\max\{r_R,r_R(\tau_*)\}$. This function is globally $1/3$-Lipschitz with respect to $g_R$. Since $r_R\asymp\epsilon_R^{1/2}$ on $\{\tau\leq\tau_*\}$, we also have $r_R\leq\widetilde r_R\leq Cr_R$. For $q\in B_{2r_R(p)}^{g_R}(p)$, it follows that
\begin{align*}
\frac13\widetilde r_R(p)\leq\widetilde r_R(q)\leq\frac53\widetilde r_R(p),
\end{align*}
which proves the claimed comparison for $r_R$. Combining this with the pointwise curvature bound and rescaling proves the remaining claim.
\end{proof}

\subsection{Pointed limits}
\label{ss:limits}

We now describe the pointed limits of the approximate metrics $g_R$, both with and without rescaling at the regularity scale.
Let $R_i\to\infty$ and choose $p_i\in M_{R_i}$. We start with the pointed spaces
\begin{align*}
    (M_{R_i},r_{R_i}(p_i)^{-2}g_{R_i},p_i).
\end{align*}
After passing to a subsequence, we obtain the following regularity-scale models, up to fixed homotheties. Here the convergence is in the Gromov--Hausdorff sense, together with local $C^{1,\gamma}$ convergence, $0<\gamma<1$, in the noncollapsed cases and on the local covers used below.

\begin{enumerate}
\item If $p_i$ remains in a compact subset of $X$, then the pointed spaces converge smoothly to the Tian--Yau space.

\item If $\tau(p_i)\to\infty$ and $x_{R_i}(p_i)\to0$, then the pointed Gromov--Hausdorff limit is a product $E\times\mathbb R$. At this scale the circle fibers collapse, while the horizontal metric tends to a fixed multiple of $g_E$. The collapse has locally uniformly bounded curvature and the lifted metrics converge locally in $C^{1,\gamma}$ on local covers.

\item If $x_{R_i}(p_i)\to x_\infty\in(0,\infty)$, the pointed Gromov--Hausdorff limit is the complete cusp model $\bm g_{\cusp}$.

\item If $x_{R_i}(p_i)\to\infty$, the pointed limit is complex hyperbolic space $\mathbb{CH}^n$.
\end{enumerate}

For (1), we can assume that $p_i\to p_\infty$. On every fixed compact subset of $X$, we have that $g_{R_i}=n^{1/n}\epsilon_{R_i}g_{\TY}$ for large $i$ and $r_{R_i}(p_i)^2 \sim n^{1/n}\epsilon_{R_i}\tau(p_\infty)^{1/n}$. So obviously the rescaled metrics converge smoothly to $\tau(p_\infty)^{-1/n}g_{\TY}$. 

For (2), the inequality $\tau(p_i)\leq x_{R_i}(p_i)^n/(n\epsilon_{R_i}^n)$ implies that $\epsilon_{R_i}/x_{R_i}(p_i) \to 0$, so 
\begin{align*}
\frac{\ell_{R_i}(p_i)^2}{r_{R_i}(p_i)^2}=\frac{1+x_{R_i}(p_i)}{x_{R_i}(p_i)+(\epsilon_{R_i}/x_{R_i}(p_i))^n} \to \infty.
\end{align*}
On the region $x_{R_i}(p_i)/2 \leq x_{R_i}\leq 2x_{R_i}(p_i)$, the estimates in Section~\ref{s:approx} and Lemma~\ref{l:modcmp} show that we can replace $g_{R_i}$ by the horn metric, with an error term also limiting to zero, up to and including two $r_{R_i}(p_i)$-scaled derivatives. In this region, $\tau \to \infty$ uniformly, and $y_{R_i} \to 0$ on the intersection with the region where  $\tau \leq 2 R_i^\alpha$. Since $\ell_{R_i} \asymp \ell_{R_i}(p_i)$, the radial distance to either boundary of this annulus is comparable to $\ell_{R_i}(p_i)$. Consequently, rescaled balls of any fixed bounded radius stay inside this annular region. On these balls we have $x_{R_i}/x_{R_i}(p_i) \to 1$. In terms of the radial arclength $s$ centered at $p_i$, we have $ds=dx_{R_i}/(r_{R_i}(p_i)\sqrt{2\dot x_{R_i}})$, so the rescaled horn metric takes the form
\begin{align*}
ds^2+\frac{x_{R_i}}{r_{R_i}(p_i)^2}g_E + \frac{2\dot x_{R_i}}{r_{R_i}(p_i)^2}\eta_0^2.
\end{align*}
The horizontal coefficient tends to $1$ in $C^{1,\gamma}$ and the circle coefficient tends to zero, which clearly implies that the pointed Gromov--Hausdorff limit is $(E\times\mathbb R,g_E+ds^2)$.

To finish (2), we need to describe the noncollapsed local covers. For this, take a trivialization of the circle bundle over a contractible chart $U\subset E$, and write $\eta_0=d\vartheta+\beta$. If we define $t=\sqrt{2\dot x_{R_i}(p_i)}\vartheta/r_{R_i}(p_i)$, then the fiber term becomes
\begin{align*}
\frac{\dot x_{R_i}}{\dot x_{R_i}(p_i)}
\left(dt+\frac{\sqrt{2\dot x_{R_i}(p_i)}}{r_{R_i}(p_i)}\beta\right)^2
\end{align*}
which limits to $dt^2$ locally in $C^{1,\gamma}$. So the lifted rescaled metrics converge in this same topology to $g_E+ds^2+dt^2$ on $U\times\mathbb R^2$. The deck translations converge to the translation action of $\mathbb R$ in the last factor, and the rescaled metrics have uniformly bounded curvature by Lemma~\ref{l:curv}.

For (3), we consider the fixed circle bundle $P$ and the momentum coordinate $x_{R_i}$. On any compact subset of $(0,\infty)$, the horn metrics converge in $C^2$ norm to $\bm g_{\cusp}$, so by Lemma~\ref{l:modcmp}, $g_{R_i}$ converges locally in $C^{1,\gamma}$ to $\bm g_{\cusp}$. The rescaled limit is $((1+x_\infty)/x_\infty)\bm g_{\cusp}$ as $r_{R_i}(p_i)^2\to x_\infty/(1+x_\infty)$.

For (4), since $x_{R_i}(p_i) \to \infty$ implies that $R_i-\tau(p_i) \to 0$, the uniform ACH asymptotics of Lemma~\ref{l:ACH} yield the pointed limit $\mathbb{CH}^n$. Then since 
$r_{R_i}(p_i) \to 1$, the rescaled metrics have the same limit.

We will next describe all of the unrescaled pointed limits. For this, define the radial arclength function
\begin{align}
\label{e:rho}
    \varrho(y)
    &=\frac{1}{\sqrt2}\int_0^y\frac{u^{(n-1)/2}}{\sqrt{1+u^{n+1}}}du
    =\frac{\sqrt2}{n+1}\operatorname{arsinh}(y^{(n+1)/2}).
\end{align}
On $M_R$, write $\rho_R=\varrho\circ y_R$, and abbreviate $\rho_R$ to $\rho$ when $R$ is fixed. On the model, this coordinate measures radial distance from the horn endpoint; on $M_R$ it is a smooth function and a radial coordinate on the end.
In the variable $y_R=\epsilon_R^{-n/(n+1)}x_R$, the horn metric is
\begin{align}
\label{e:horny}
    g_{\mH,\epsilon_R}
    =\frac{c_n}{R}y_Rg_E+d\rho_R^2
    +2\left(\frac{c_n}{R}\right)^2\frac{1+y_R^{n+1}}{y_R^{n-1}}\eta_0^2.
\end{align}
After passing to a subsequence, the following cases exhaust the unrescaled limits.
\begin{enumerate}
\item If $\tau(p_i)/R_i\to\vartheta\in[0,1)$, then
\begin{align*}
(M_{R_i},g_{R_i},p_i)\longrightarrow([0,\infty),d\rho^2,\varrho(y_\vartheta))
\end{align*}
in the pointed Gromov--Hausdorff topology, where $y_\vartheta\in[0,\infty)$ is determined by
\begin{align*}
\frac{1}{c_n}\int_0^{y_\vartheta}\frac{u^{n-1}}{1+u^{n+1}}du=\vartheta.
\end{align*}
\item If $\tau(p_i)/R_i\to1$ and $R_i-\tau(p_i)\to\infty$, then
\begin{align*}
(M_{R_i},g_{R_i},p_i)\longrightarrow(\mathbb R,d\rho^2,0)
\end{align*}
in the pointed Gromov--Hausdorff topology.
\item If $R_i-\tau(p_i)\to d\in(0,\infty)$, then the pointed Gromov--Hausdorff limit is the complete cusp model $(\mathcal M_{\cusp},\bm g_{\cusp},p_\infty)$, with $x(p_\infty)=d^{-1}$.
\item If $R_i-\tau(p_i)\to0$, then the pointed Gromov--Hausdorff limit is complex hyperbolic space with $\operatorname{Ric}=-(n+1)g$.
\end{enumerate}

For the first case, \eqref{e:horny} and Lemma~\ref{l:modcmp} give collapse to $d\rho_R^2$ on compact positive $y_R$-intervals. To include the endpoint, the Tian--Yau comparison and the Calabi radial length give
\begin{align*}
\operatorname{diam}_{g_R}\{\tau\leq2R^\alpha\}
\leq C\epsilon_R^{1/2}R^{\alpha(n+1)/(2n)}\to0.
\end{align*}
By connecting points to this region by radial paths, we obtain, for each fixed small 
$a>0$,
\begin{align*}
\limsup_{R\to\infty}\operatorname{diam}_{g_R}\{y_R\leq a\}\leq2\varrho(a).
\end{align*}
Since $\varrho(a) \to 0$ as $a \to 0$ and $\varrho(y) \to \infty$ as $y \to \infty$, we obtain the claimed half-line limit. Notice that the same estimate also shows that $\operatorname{diam}_{g_{R_i}}(M_{S_i}) \to 0$ whenever $S_i/R_i \to 0$.

In the second case, we have $y_{R_i}(p_i) \to \infty$ and $x_{R_i}(p_i) \to 0$. Since $\varrho(y)=2^{-1/2}\log y+O(1)$ as $y\to\infty$, the ratio $y_{R_i}/y_{R_i}(p_i)$ is uniformly bounded both above and below on any fixed bounded interval in the coordinate $\rho_{R_i}-\rho_{R_i}(p_i)$. So $x_{R_i} \to 0$ uniformly there, and both of the transverse coefficients in \eqref{e:horny} tend to zero. This description also holds for $g_{R_i}$. Since the lower endpoint recedes to infinite distance and these intervals exhaust $\mathbb R$, the claimed limit follows. 

For the remaining cases, consider the identity
\begin{align}
\label{pliden}
R_i-\tau(p_i)=\int_{x_{R_i}(p_i)}^\infty\frac{dt}{t^2+\epsilon_{R_i}^n t^{1-n}}.
\end{align}
When $\tau(p_i)/R_i \to 1$, we have $y_{R_i}(p_i)\to\infty$, so \eqref{pliden} implies that $x_{R_i}(p_i)(R_i-\tau(p_i))\to1$. Thus the third and fourth cases follow from the preceding cusp and complex hyperbolic convergence arguments without rescaling.

We will establish the corresponding limits for the Cheng--Yau metrics in Section~\ref{s:nonlin}.

\section{Mixed-scale weighted norms and Schauder estimates}
\label{s:norms}

In this section, we introduce the weighted norms for the linear and nonlinear analysis.
Fix a sufficiently large constant $\tau_*$, independent of $R$, such that $\{\tau>\tau_*/2\}\subset X\setminus K$. 

\begin{definition}
A function $f:\{\tau>\tau_*\}\rightarrow\mathbb R$ is called \emph{radial} if it is constant on each level set of $\tau$.
\end{definition}

Recall the radial arclength coordinate $\rho$ from \eqref{e:rho}.
Since $\rho$ is an increasing function of $\tau$ with $d\rho/d\tau=\sqrt{\dot x_R/2}$, we define the radial vector field $\partial_\rho=\sqrt{2/\dot x_R}\,\partial_\tau$, with $\partial_\tau$ as in \eqref{e:partialtau}; thus $\partial_\rho$ differentiates in $\rho$ at fixed $\xi\in P$. For a radial function $f=F(\rho)$, we have $\partial_\rho^j f=F^{(j)}(\rho)$.
The radial scale has the following geometric interpretation.

\begin{lemma}
\label{l:radODE}
Fix a sufficiently large $\tau_*$. Then for every smooth radial function $f$ on $\{\tau>\tau_*\}$, we have
\begin{align*}
    \Delta_{\omega_R^0}f=A_R(\rho)\partial_{\rho\rho}f
    +B_R(\rho)\partial_\rho f,
\end{align*}
where $A_R\asymp1$ and, for $j=0,1$,
\begin{align}
\label{e:ODEest}
    \ell_R^j|\partial_\rho^jA_R|
    +\ell_R^{j+1}|\partial_\rho^jB_R|\leq C,
\end{align}
with $C$ independent of $R$.
\end{lemma}
\begin{proof}
Let
\begin{align*}
    D=y_R\partial_{y_R}=x_R\partial_{x_R},\qquad
    a_R=\frac{\partial_\tau\psi_R^0}{x_R},\qquad
    b_R=\frac{\partial_\tau^2\psi_R^0}{\dot x_R}.
\end{align*}
Write $\chi_R=\chi(\tau/R^\alpha)$ and $F=\psi_{\mH,\epsilon_R}-n^{1/n}\epsilon_R\psi_{\Cal}$.
As in the proof of Proposition~\ref{p:horncmp}, the potential expansion and \eqref{e:tauy} give
\begin{align*}
    |D^mF|\leq Cy_R^{2n+2},\qquad |D^m\chi_R|\leq C,
    \qquad 0\leq m\leq4,
\end{align*}
on $\{\tau\leq2R^\alpha\}$. Since
\begin{align*}
    a_R=1-\ell_R^{-2}D(\chi_RF),\qquad
    b_R=a_R+Da_R,\qquad \ell_R^{-2}=1+y_R^{-n-1},
\end{align*}
we obtain
\begin{align*}
    |D^j(a_R-1)|+|D^j(b_R-1)|\leq Cy_R^{n+1},
    \qquad j=0,1,2.
\end{align*}
Outside this region, we have $a_R=b_R=1$. In particular, $a_R,b_R\asymp1$ for large $R$.

For a radial function $f$, the Calabi ansatz gives
\begin{align*}
    \Delta_{\omega_R^0}f
    =\frac{\partial_\tau^2f}{b_R\dot x_R}
    +\frac{n-1}{a_Rx_R}\partial_\tau f.
\end{align*}
Since $\partial_\tau\rho=\sqrt{\dot x_R/2}$, this becomes
\begin{align*}
    \Delta_{\omega_R^0}f
    &=A_R\partial_{\rho\rho}f+B_R\partial_\rho f,\\
    A_R&=\frac{1}{2b_R},\\
    \ell_R B_R
    &=\frac{1}{\sqrt2}
    \left(
        \frac{n-1}{a_R}
        +\frac{2y_R^{n+1}+1-n}
        {2b_R(1+y_R^{n+1})}
    \right).
\end{align*}
The lemma follows by differentiating once and using
\begin{align*}
    \partial_\rho=\frac{\sqrt2}{\ell_R}D,\qquad
    D\log\ell_R=\frac{n+1}{2(1+y_R^{n+1})}.
\end{align*}
\end{proof}

Fix $0<\beta<1$, $k\in\mathbb N_0$, and $\delta\in\RR$.
From now on, we take the weight function $w=\tau^{-\delta}$.
For $p\in M_R$, Lemma~\ref{l:curv} gives $|\sec|\leq\Lambda$ for $r_R(p)^{-2}g_R$ on $B_{2r_R(p)}(p)$, with $\Lambda$ independent of $R$ and $p$. Fix $\kappa_0=\min\{1,\pi/(2\sqrt\Lambda)\}$, and let $\mathbb B_p\subset T_pM_R$ be the ball of radius $\kappa_0r_R(p)$ about $0$ with respect to the inner product $g_R(p)$. Then $\exp_p:\mathbb B_p\to M_R$ is a local diffeomorphism, and we lift $g_R$ to the pullback metric $\exp_p^*g_R$ on $\mathbb B_p$, with base point $\tilde p=0$. By Rauch comparison, $\exp_p^*g_R$ is uniformly equivalent to $g_R(p)$ on $\mathbb B_p$, so $r_R(p)^{-2}\exp_p^*g_R$ is uniformly non-collapsed on balls contained in $\mathbb B_p$. Let $\widetilde B_{\kappa r_R(p)}(\tilde p)$ denote the ball of radius $\kappa r_R(p)$ about $\tilde p$ with respect to $\exp_p^*g_R$. The local injectivity-radius estimate of \cite{CGT1982} (see also \cite{CFG1992}) gives $i_0>0$ and $\kappa\in(0,\kappa_0/2)$, independent of $R$ and $p$, such that the injectivity radius of $r_R(p)^{-2}\exp_p^*g_R$ is at least $i_0$ at every point of $\widetilde B_{\kappa r_R(p)}(\tilde p)$.
All H\"older seminorms below are computed on $\widetilde B_{\kappa r_R(p)}(\tilde p)$, where we use parallel transport to compare tensors.

For a tensor $T$ on an open set $U\subset M_R$, we define
\begin{align*}
    \|T\|_{C_{w,r}^{k,\beta}(U)}
    :=\sup_{p\in U}w(p)^{-1}\Big(\sum_{j=0}^k r_R(p)^j\left|\nabla^jT(p)\right| + r_R(p)^{k+\beta}
    \left[\nabla^k\widetilde T\right]_{C^{0,\beta}
    (\widetilde B_{\kappa r_R(p)}(\tilde p))} \Big).
\end{align*}
Here $\widetilde T=\exp_p^*T$, and $\nabla$ in the seminorm denotes the Levi-Civita connection of $\exp_p^*g_R$. Since $\exp_p$ is a local isometry for this metric, we have $\nabla^k\widetilde T=\exp_p^*(\nabla^kT)$.
If the tensor is defined only on $U$, we take the seminorm on the intersection of the lifted ball with $\exp_p^{-1}(U)$.
If $V\subset M_R\cap\{\tau>\tau_*/2\}$ is a radial domain and $f$ is radial on $V$, we set
\begin{align*}
    \|f\|_{C_{w,\ell;\,r}^{k,\beta}(V)}
    :=\sup_{p\in V} w(p)^{-1}\Big(\sum_{j=0}^k\ell_R(p)^j\left|\partial_\rho^jf(p)\right| 
    +\ell_R(p)^kr_R(p)^\beta
    \left[\partial_\rho^kf\right]_{C^{0,\beta}(I_{p,r})} \Big),
\end{align*}
where $I_{p,r}=(\rho(p)-2\kappa r_R(p),\rho(p)+2\kappa r_R(p))\cap\rho(V)$. In this case, the H\"older seminorm is the ordinary one-dimensional seminorm in the coordinate $\rho$, with respect to the Euclidean distance on the interval:
\begin{align*}
    [\partial_\rho^kf]_{C^{0,\beta}(I_{p,r})}
    =\sup_{\substack{\rho_1,\rho_2\in I_{p,r}\\\rho_1\neq\rho_2}}
      \frac{|\partial_\rho^kf(\rho_1)-\partial_\rho^kf(\rho_2)|}
           {|\rho_1-\rho_2|^\beta}.
\end{align*}
Thus radial derivatives are weighted at the scale $\ell_R$, but the H\"older differences are measured on intervals at the regularity scale $r_R$, which can be much shorter.

For $p\in M_R\setminus K$, let $\Sigma_p=\{\tau=\tau(p)\}$, and let $d\sigma_R$ denote the volume measure of the induced metric $g_R^0|_{\Sigma_p}$. Define the normalized slice measure
\begin{align*}
    d\mu_0=\frac{d\sigma_R}{\int_{\Sigma_p}d\sigma_R},
\end{align*}
which is independent of $\tau$, and set
\begin{align*}
    \bar u(p)=\int_{\Sigma_p}u\,d\mu_0,
    \quad u^\perp(p)=u(p)-\bar u(p).
\end{align*}
Set $\theta_R=r_R^2/\ell_R^2$.
Define the mixed-scale norm by
\begin{align}
\label{e:split}
    \|u\|_{\mathcal E_R^{k,\beta}}
    &=
    \|u\|_{C_{w,r}^{k,\beta}(\{\tau<2\tau_*\})}
    +\|\bar u\|_{C_{w,\ell;\,r}^{k,\beta}(\{\tau>\tau_*\})}
    +\|u^\perp\|_{C_{\theta_Rw,r}^{k,\beta}(\{\tau>\tau_*\})},
\end{align}
and
\begin{align*}
    \|f\|_{\mathcal F_R^{k,\beta}}
    =\|f\|_{C_{\ell_R^{-2}w,r}^{k,\beta}(M_R)}.
\end{align*}
We also write
\begin{align*}
    \|u\|_{\mathcal E_R^0}
    ={}&\|u\|_{C_w^0(\{\tau<2\tau_*\})}
    +\|\bar u\|_{C_w^0(\{\tau>\tau_*\})}
    +\|u^\perp\|_{C_{\theta_Rw}^0(\{\tau>\tau_*\})}.
\end{align*}
Any other choice of $\tau_*$ with $\{\tau>\tau_*/2\}\subset X\setminus K$ gives an equivalent norm, with constants independent of $R$.

For every $0<\beta<1$, on each $g_R$-ball of a fixed sufficiently small radius centered in $\{x_R\geq1/2\}$ we have
\begin{align}
\label{e:rhoend}
    \|d\rho\|_{C^{0,\beta}}+\|\nabla d\rho\|_{C^{0,\beta}}
    +\|\partial_\rho\|_{C^{0,\beta}}+\|\nabla_{\partial_\rho}\partial_\rho\|_{C^{0,\beta}}\leq C_\beta,
\end{align}
where $\nabla$ is the Levi-Civita connection of $g_R$ and $C_\beta$ is independent of $R$ and the center of the ball. Indeed, since $\nabla_{\partial_\rho}\partial_\rho=(\nabla\partial_\rho)(\partial_\rho)$, it suffices to bound $d\rho$ and $\partial_\rho$ in $C^2(g_R)$ on these balls, that is, together with their first two $g_R$-covariant derivatives. Fix $A$ large enough that $\{x_R\geq A\}$ lies in the collar of Lemma~\ref{l:ACH}.

On $\{1/4\leq x_R\leq2A\}$ we use the coordinates $(x_R,\xi)$, in which $d\rho=dx_R/\sqrt{2\dot x_R}$ and $\partial_\rho=\sqrt{2\dot x_R}\,\partial_{x_R}$. Here $\dot x_R=x_R^2+\epsilon_R^nx_R^{1-n}$ is uniformly positive and has $x_R$-derivatives through order two bounded by constants independent of $R$. By \eqref{e:gR0form} and Lemma~\ref{l:modcmp}, the coefficients of $g_R$ and its inverse in local $(x_R,\xi)$ coordinates have derivatives through order two bounded by constants independent of $R$. This gives the required bounds on this region.

On $\{x_R\geq A\}$, put $s=R-\tau$ and $W=\partial_\tau$. The identities $d\rho=\sqrt{s^2\dot x_R/2}\,(d\tau/s)$ and $\partial_\rho=\sqrt{2/(s^2\dot x_R)}\,sW$ and Lemma~\ref{l:modelflow} give the required $C^2(g_R)$ bounds. This proves \eqref{e:rhoend}.

Let $L_R=\Delta_{\omega_R}-(n+1)$ and $L_R^0=\Delta_{\omega_R^0}-(n+1)$. The model operator $L_R^0$ preserves the radial and mean-zero components on the end. We first prove the boundedness of averaging in the weighted H\"older norm and estimate the averaging errors where $x_R$ is bounded.

\begin{lemma}
\label{l:average}
Fix a sufficiently large $\tau_*$. Then the averaging operator $f\mapsto\bar f$ is bounded on $C_{\ell_R^{-2}w,r}^{0,\beta}(\{\tau>\tau_*/2\})$, with
\begin{align}
\label{e:avbound}
    \|\bar f\|_{C_{\ell_R^{-2}w,r}^{0,\beta}}
    +\|f^\perp\|_{C_{\ell_R^{-2}w,r}^{0,\beta}}
    \asymp\|f\|_{C_{\ell_R^{-2}w,r}^{0,\beta}}.
\end{align}
For each fixed $A>0$, set $D_A=\{\tau>\tau_*/2,\ x_R<A\}$. Then for all $u\in\mathcal E_R^{2,\beta}$,
\begin{align}
\label{e:averror}
    \|L_R^0\bar u-\overline{L_Ru}\|_{C_{\ell_R^{-2}w,r}^{0,\beta}(D_A)}
    +\|L_R(u^\perp)-(L_Ru)^\perp\|_{C_{\ell_R^{-2}w,r}^{0,\beta}(D_A)}\leq\varepsilon_A(\tau_*)\|u\|_{\mathcal E_R^{2,\beta}},
\end{align}
where the constants are independent of $R$, and $\varepsilon_A(\tau_*)\to0$ as $\tau_*\to\infty$.
\end{lemma}
\begin{proof}
Write $P_Ru=\bar u$. Since $d\mu_0$ is independent of $\rho$, $P_R$ commutes with $\partial_\rho$.
Moreover, with $A_R$ and $B_R$ as in Lemma~\ref{l:radODE}, the model Laplacian decomposes as
\begin{align*}
\Delta_{\omega_R^0}f
=A_R(\rho)\partial_{\rho\rho}f+B_R(\rho)\partial_\rho f
+\frac12\Delta_{\Sigma_\rho}f.
\end{align*}
Here $\Sigma_\rho$ is the level set with radial coordinate $\rho$, and $\Delta_{\Sigma_\rho}$ is the Riemannian Laplacian of $g_R^0|_{\Sigma_\rho}$. Since $\Sigma_\rho$ is compact without boundary, the divergence theorem gives
\begin{align*}
\int_{\Sigma_\rho}\Delta_{\Sigma_\rho}f\,d\mu_0=0.
\end{align*}
Hence $P_R$ also commutes with $L_R^0$.

The Tian--Yau comparison and Lemma~\ref{l:modcmp} bound $|d\rho|_{g_R}$ and $|\partial_\rho|_{g_R}$ on bounded $x_R$-ranges of the end, and \eqref{e:rhoend} gives these bounds for $x_R\geq1/2$.
For nearby $p,q$, choose any $p'\in\Sigma_{\rho(p)}$, and let $q'\in\Sigma_{\rho(q)}$ have the same $P$-coordinate as $p'$. Then
\begin{align}
\label{rhopq}
d_{g_R}(p',q')
\leq C
|\rho(p)-\rho(q)|
\leq Cd_{g_R}(p,q).
\end{align}
The first inequality follows by integrating $|\partial_\rho|_{g_R}$ along the radial segment from $p'$ to $q'$. The second follows from the bound on $|d\rho|_{g_R}$.
As in \eqref{rcompare} for $r_R$, on each $r_R$-scale neighborhood the functions $\ell_R$ and $w$ are uniformly comparable to their values at $p$. Using this together with \eqref{rhopq}, we can average the local H\"older estimates for $f$ and obtain a uniform bound for $P_R$.
Since $f^\perp=f-P_Rf$, \eqref{e:avbound} follows.

Set $Q_R=L_R-L_R^0$. Since $P_R$ commutes with $L_R^0$, we have
\begin{align*}
L_R^0\bar u-\overline{L_Ru}
&=-P_RQ_Ru,\\
L_R(u^\perp)-(L_Ru)^\perp
&=P_RQ_Ru-Q_R\bar u.
\end{align*}
On $D_A$, by the Tian--Yau asymptotics and Lemma~\ref{l:modcmp}, we have
\begin{align}
\label{e:Qbound}
|Q_Rf|\leq C_Ae^{-c\sqrt{\tau}}
\left(
|(\nabla^0)^2f|_{g_R^0}
+r_R^{-1}|df|_{g_R^0}
\right),
\end{align}
where $\nabla^0=\nabla_{g_R^0}$, and the corresponding $r_R$-scaled $C^{0,\beta}$ estimates also hold. For the radial component, we have
\begin{align}
\label{e:raderr}
Q_R\bar u
&=\frac12\left(
|d\rho|_{g_R}^2-|d\rho|_{g_R^0}^2
\right)\bar u''+
\left(
\Delta_{\omega_R}\rho-\Delta_{\omega_R^0}\rho
\right)\bar u'.
\end{align}
The model estimates \eqref{eq:rhomodel} give $|d\rho|+\ell_R|\nabla^0d\rho|\leq C$, including the corresponding $r_R$-scaled H\"older bounds.
Furthermore,
\begin{align*}
\frac{\ell_R^2}{r_R^2}
=\frac{(1+x_R)x_R^n}{x_R^{n+1}+\epsilon_R^n}
\leq n(1+A)\tau,
\qquad
r_R^{-2}\theta_R=\ell_R^{-2}.
\end{align*}
Here we used $\tau\geq x_R^n/(n(x_R^{n+1}+\epsilon_R^n))$. By \eqref{e:raderr} and the bound on $\ell_R^2/r_R^2$, estimating $Q_R\bar u$ introduces at most polynomial factors in $\tau$, which are absorbed by $e^{-c\sqrt{\tau}}$ after decreasing $c>0$ if necessary. Hence
\begin{align*}
\|Q_R\bar u\|_{C_{\ell_R^{-2}w,r}^{0,\beta}(D_A)}\leq C_Ae^{-c\sqrt{\tau_*}}\|u\|_{\mathcal E_R^{2,\beta}}.
\end{align*}
For $Q_R(u^\perp)$,~\eqref{e:Qbound} and $r_R^{-2}\theta_R=\ell_R^{-2}$ give
\begin{align*}
\|Q_R(u^\perp)\|_{C_{\ell_R^{-2}w,r}^{0,\beta}(D_A)}\leq C_Ae^{-c\sqrt{\tau_*}}\|u\|_{\mathcal E_R^{2,\beta}}.
\end{align*}
The H\"older product estimate and the boundedness of $P_R$ then give \eqref{e:averror}. On the overlap $\tau_*/2<\tau<\tau_*$, using the $C_{w,r}^{2,\beta}$ term in~\eqref{e:split} introduces at most polynomial factors in $\tau_*$, which are again absorbed by the exponential decay.
\end{proof}

\begin{proposition}
There is a constant $C$, independent of $R$, such that for all $u\in\mathcal E_R^{2,\beta}$,
\begin{align}
\label{e:Schauder}
    \|u\|_{\mathcal E_R^{2,\beta}}
    \leq C\Big(
        \|u\|_{\mathcal E_R^0}
        +\|L_Ru\|_{\mathcal F_R^{0,\beta}}
    \Big).
\end{align}
\end{proposition}
\begin{proof}
For the three terms in \eqref{e:split}, we prove the following estimates.
\begin{align}\label{eq:compact_region_schauder}
    \|u\|_{C_{w,r}^{2,\beta}(\{\tau<2\tau_*\})}
    \leq C\left(\|L_Ru\|_{\mathcal F_R^{0,\beta}}
                  +\|u\|_{\mathcal E_R^0}\right),
\end{align}
\begin{align}\label{eq:uperp_estimate}
\begin{split}
    \|u^\perp\|_{C_{\theta_Rw,r}^{2,\beta}(\{\tau>\tau_*\})}
    &\leq C\|L_Ru\|_{\mathcal F_R^{0,\beta}}+C_{\tau_*}\|u\|_{\mathcal E_R^0}\\
    &\quad+C\varepsilon_4(\tau_*)\|u\|_{\mathcal E_R^{2,\beta}},
\end{split}
\end{align}
\begin{align}\label{eq:schauder_average_final}
\begin{split}
    \|\bar u\|_{C_{w,\ell;\,r}^{2,\beta}(\{\tau>\tau_*\})}
    &\leq C\|L_Ru\|_{\mathcal F_R^{0,\beta}}+C_{\tau_*}\|u\|_{\mathcal E_R^0}\\
    &\quad+C\varepsilon_4(\tau_*)\|u\|_{\mathcal E_R^{2,\beta}}.
\end{split}
\end{align}
The constant multiplying $\varepsilon_4(\tau_*)$ is independent of $R$ and $\tau_*$. The other constants are independent of $R$.

\medskip
\noindent\textbf{Step 1.} We prove the estimate \eqref{eq:compact_region_schauder}.
By \eqref{rcompare} and the weight comparison in the proof of Lemma~\ref{l:average}, $r_R$, $\ell_R$, and $w$ are uniformly comparable to their values at $p$ on each $r_R$-scale neighborhood. 
On the lifted ball, set $g_{R,p}=r_R(p)^{-2}\exp_p^*g_R$. Lemma~\ref{l:curv} and noncollapsing give a uniform harmonic radius and $C^{1,\gamma}$ bounds for $g_{R,p}$, with $\gamma\in(\beta,1)$; see \cite{anderson1990convergence}.
The usual Schauder estimate therefore applies to
\begin{align}
    \label{eq:schauder_scaled_operator}r_R(p)^2L_R=\Delta_{r_R(p)^{-2}\omega_R}-(n+1)r_R(p)^2.
\end{align}
Scaling back gives \eqref{eq:compact_region_schauder}, since $r_R\asymp\ell_R$ on the enlarged region $\{\tau<3\tau_*\}$.

\medskip
\noindent\textbf{Step 2.} We prove \eqref{eq:uperp_estimate} for the mean-zero component $u^\perp$.
Set $D=\{\tau>\tau_*,\ x_R<2\}$ and $D_4=\{\tau>\tau_*/2,\ x_R<4\}$.
The interior Schauder estimate for the operator in \eqref{eq:schauder_scaled_operator}, together with $r_R^{-2}\theta_R=\ell_R^{-2}$, gives the following estimate, with $C$ independent of $\tau_*$ and $C_{\tau_*}$ independent of $R$:
\begin{align}
\label{normperp}
    \|u^\perp\|_{C_{\theta_Rw,r}^{2,\beta}(D)}
    \leq C\|L_R(u^\perp)\|_{C_{\ell_R^{-2}w,r}^{0,\beta}(D_4)}
                        +C_{\tau_*}\|u\|_{\mathcal E_R^0}.
\end{align}
Applying \eqref{e:avbound} to $L_Ru$ and \eqref{e:averror} with $A=4$ gives 
\begin{align}\label{eq:error_D4}
    \|L_R^0\bar u\|_{C_{\ell_R^{-2}w,r}^{0,\beta}(D_4)}
    +\|L_R(u^\perp)\|_{C_{\ell_R^{-2}w,r}^{0,\beta}(D_4)}\leq C\|L_Ru\|_{\mathcal F_R^{0,\beta}}
              +\varepsilon_4(\tau_*)\|u\|_{\mathcal E_R^{2,\beta}}.
\end{align}
 Substituting \eqref{eq:error_D4} into \eqref{normperp} proves \eqref{eq:uperp_estimate} on $D$.

On $\{x_R>3/2\}$, we claim that
\begin{align}\label{normfinal}
    \|\bar u\|_{C_{w,\ell;\,r}^{2,\beta}(\{x_R>3/2\})}
    +\|u^\perp\|_{C_{\theta_Rw,r}^{2,\beta}(\{x_R>3/2\})}
    \leq C\left(\|L_Ru\|_{\mathcal F_R^{0,\beta}}+\|u\|_{\mathcal E_R^0}\right).
\end{align}
Since $r_R\asymp\ell_R\asymp\theta_R\asymp1$ on $\{x_R>1/2\}$, the interior Schauder estimate bounds $\|u\|_{C_{w,r}^{2,\beta}(\{x_R>1\})}$ by the right-hand side of \eqref{normfinal}.
Since $d\mu_0$ is independent of $\rho$, we have $\partial_\rho^j\bar u=\overline{\partial_\rho^j u}$ for $j=0,1,2$. The identities
\begin{align*}
    \partial_\rho u=du(\partial_\rho),\qquad
    \partial_\rho^2u=\nabla^2u(\partial_\rho,\partial_\rho)+du(\nabla_{\partial_\rho}\partial_\rho)
\end{align*}
and the bounds for $\partial_\rho$ and $\nabla_{\partial_\rho}\partial_\rho$ in \eqref{e:rhoend} control the local $C^{0,\beta}$ norms of these derivatives by the local $C^{2,\beta}$ norm of $u$.
Applying \eqref{e:avbound} to $u$, $\partial_\rho u$, and $\partial_\rho^2u$ gives the radial $C^{2,\beta}_{w,\ell;\,r}$ bound for $\bar u$ in \eqref{normfinal}.
Using the formulas $d\bar u=\bar u'\,d\rho$ and $\nabla^2\bar u=\bar u''\,d\rho\otimes d\rho+\bar u'\nabla d\rho$ together with \eqref{e:rhoend}, we then bound the covariant norm $\|\bar u\|_{C^{2,\beta}_{w,r}(\{x_R>3/2\})}$ by $C\|u\|_{C^{2,\beta}_{w,r}(\{x_R>1\})}$.
On $\{x_R>3/2\}$, we have $\|u^\perp\|_{C^{2,\beta}_{w,r}}\leq\|u\|_{C^{2,\beta}_{w,r}}+\|\bar u\|_{C^{2,\beta}_{w,r}}$ by the triangle inequality. Since $\theta_R\asymp1$ there, \eqref{normfinal} follows.
Finally, since $D$ and $\{x_R>3/2\}$ cover $\{\tau>\tau_*\}$, \eqref{eq:uperp_estimate} follows from the estimate on $D$ and \eqref{normfinal}.

\medskip
\noindent\textbf{Step 3.} We prove \eqref{eq:schauder_average_final} for the slice average $\bar u$.
For $p\in D$, we take an interval centered at $\rho(p)$ of length $c\ell_R(p)$ and contained in $\rho(D_4)$, where $c>0$ is fixed and sufficiently small. Since $\partial_\rho\log x_R=\sqrt2/\ell_R$, the functions $\ell_R,r_R,w$ are uniformly comparable to their values at $p$ on this interval (for $w$ we also use \eqref{e:tauy}).
By Lemma~\ref{l:radODE}, $A_R\asymp1$, and \eqref{e:ODEest} gives uniform coefficient bounds after rescaling. Together these yield an interior $C^2$ estimate in terms of the suprema of $\bar u$ and $L_R^0\bar u$.
The equation for $\bar u$ reads
\begin{align}
    \label{eq:schauder_radial_identity}A_R\bar u''=L_R^0\bar u-B_R\bar u'+(n+1)\bar u.
\end{align}
Taking H\"older differences in \eqref{eq:schauder_radial_identity} on the shorter $r_R$-scale intervals, we use \eqref{e:ODEest}, the interior $C^2$ bound for $\bar u$, and the $C^{0,\beta}$ norm of $L_R^0\bar u$ to estimate $\bar u''$. This gives
\begin{align}
    \label{eq:schauder_average_inner}\|\bar u\|_{C_{w,\ell;\,r}^{2,\beta}(D)}
    \leq C\left(\|L_R^0\bar u\|_{C_{\ell_R^{-2}w,r}^{0,\beta}(D_4)}
                        +\|u\|_{\mathcal E_R^0}\right).
\end{align}
Applying \eqref{eq:error_D4} in \eqref{eq:schauder_average_inner} controls $\bar u$ on $D$. The estimate on $\{x_R>3/2\}$ follows from \eqref{normfinal}, proving \eqref{eq:schauder_average_final}.

\medskip
\noindent\textbf{Step 4.} Adding \eqref{eq:compact_region_schauder}, \eqref{eq:uperp_estimate}, and \eqref{eq:schauder_average_final}, and using the definition \eqref{e:split}, we obtain
\begin{align*}
    \|u\|_{\mathcal E_R^{2,\beta}}
    \leq C_1\left(\|L_Ru\|_{\mathcal F_R^{0,\beta}}
                   +\|u\|_{\mathcal E_R^0}\right)
         +C_2\varepsilon_4(\tau_*)\|u\|_{\mathcal E_R^{2,\beta}}.
\end{align*}
Since $C_2$ is independent of $\tau_*$, we may choose $\tau_*$ so large that $C_2\varepsilon_4(\tau_*)\leq1/2$.
Absorbing the last term proves \eqref{e:Schauder}.
\end{proof}

\section{The linearized operator and the obstruction space}
\label{s:linopobs}

In this section, we study the linearized operator and show that it is uniformly invertible modulo a one-dimensional obstruction.

\subsection{Fixed-parameter invertibility}

We consider the operator $L_R=\Delta_{\omega_R}-(n+1)$.

\begin{proposition}
\label{p:Liniso}
For any fixed $R\gg1$, and any $\delta \in \RR$, the mapping
\begin{align*}
    L_R:\mathcal E_R^{2,\beta}\to\mathcal F_R^{0,\beta}
\end{align*}
is an isomorphism of Banach spaces.
\end{proposition}

\begin{proof}
Fix $R$. The metric $g_R$ is complete, and the functions $r_R$, $\ell_R$, $w$, and $\theta_R$ are bounded above and below by positive constants, which may depend on $R$. Thus the norms on $\mathcal E_R^{2,\beta}$ and $\mathcal F_R^{0,\beta}$ are equivalent to the usual uniformly local H\"older norms on $(M_R,g_R)$. In particular, $L_R$ is bounded.

The fixed metric $g_R$ has Ricci curvature bounded from below, so the Omori--Yau maximum principle \cite{yau1975harmonic} shows that the bounded kernel of $L_R$ is trivial. For surjectivity, let $f\in\mathcal F_R^{0,\beta}$ and solve
\begin{align*}
    \begin{cases}
       L_Ru_j=f & \text{in }\Omega_j,\\
       u_j=0 & \text{on }\partial\Omega_j,
    \end{cases}
\end{align*}
on a smooth compact exhaustion $\Omega_j\Subset M_R$. The maximum principle gives
\begin{align*}
    \|u_j\|_{C^0(\Omega_j)}
    \leq\frac{1}{n+1}\|f\|_{C^0(M_R)}.
\end{align*}
Interior Schauder estimates and a diagonal subsequence produce a bounded global solution $u$. For fixed $R$, $g_R$ has bounded geometry, so the interior Schauder estimates give a uniform local $C^{2,\beta}$ bound; hence $u\in\mathcal E_R^{2,\beta}$. Since $L_R$ is a bounded linear bijection between Banach spaces, its inverse is also bounded.
\end{proof}

\subsection{The obstruction space}

For the horn metric, a radial function $v$ satisfies 
\begin{align*}
\begin{split}
\Delta_{\bm{\omega_{\mH,\epsilon}}}v
&=x^{1-n}\frac{d}{dx}
\left((x^{n+1}+\epsilon^n)\frac{dv}{dx}\right)\\
&=y^{1-n}\frac{d}{dy}
\left((1+y^{n+1})\frac{dv}{dy}\right),
\qquad x=\epsilon^{\frac{n}{n+1}}y.
\end{split}
\end{align*}
Thus, for a function $U=U(y)$, define
\begin{align*}
    \mathcal L_\infty U
    =y^{1-n}\frac d{dy}
    \left((1+y^{n+1})\frac{dU}{dy}\right)-(n+1)U.
\end{align*}

\begin{lemma}
\label{lem:U0}
There is a unique solution $U_0$ of
\begin{align*}
    \mathcal L_\infty U_0=0,\qquad U_0(0)=1,\qquad
    \lim_{y\rightarrow\infty}U_0(y)=0.
\end{align*}
It is positive and strictly decreasing, and
\begin{align*}
    U_0(y)&=\frac{1}{n+2}y^{-(n+1)}+O(y^{-2(n+1)}),
    \qquad y\rightarrow\infty.
\end{align*}
Moreover, all solutions of $\mathcal L_\infty U=0$ on $(0,\infty)$ are of the form $c_1y+c_2U_0$.
\end{lemma}

\begin{proof}
Since $\mathcal L_\infty y=0$, looking for solutions of the form $U=yv$ gives
\begin{align*}
    \frac{d}{dy}\left(y^2(1+y^{n+1})v'\right)=0.
\end{align*}
Hence a second solution is
\begin{align*}
    U_0(y)=y\int_y^\infty\frac{dt}{t^2(1+t^{n+1})}.
\end{align*}
This is positive, and 
\begin{align*}
    U_0(0)=1,\qquad \lim_{y\rightarrow\infty}U_0(y)=0,\\
    U_0'(y)=-(n+1)\int_y^\infty
    \frac{t^{n-1}}{(1+t^{n+1})^2}\,dt<0.
\end{align*}
The expansion is a direct consequence of the integral formula. As $y$ and $U_0$ are linearly independent, every solution has the stated form, and $U_0$ is uniquely determined by the two boundary conditions.
\end{proof}

\begin{lemma}
\label{lem:V0}
There is a unique solution $V_0$ of
\begin{align*}
    \mathcal L_\infty V_0=U_0,\qquad V_0'(0)=0,\qquad
    \lim_{y\rightarrow\infty}V_0(y)=0.
\end{align*}
It is negative and satisfies
\begin{align*}
    V_0(y)&=-\frac{1}{(n+2)^2}y^{-(n+1)}\log y
    +O(y^{-(n+1)}),
    \qquad y\rightarrow\infty,
\\
    V_0(y)&=V_0(0)+O(y^{n+1}),
    \qquad y\rightarrow0.
\end{align*}
\end{lemma}

\begin{proof}
Variation of parameters using the two solutions $y$ and $U_0$ gives
\begin{align}\label{eq:integral_formula_V_0}
 V_0(y)={}&c_VU_0(y)
 -y\int_y^\infty s^{n-1}U_0(s)^2\,ds
 -U_0(y)\int_0^y s^nU_0(s)\,ds,
\end{align}
where
\begin{align*}
    c_V=\frac{1}{U_0'(0)}
    \int_0^\infty s^{n-1}U_0(s)^2\,ds<0.
\end{align*}
The choice of $c_V$ gives $V_0'(0)=0$, and the formula also gives $V_0(y)\to0$ as $y\to\infty$. Every term in the formula is negative, so $V_0<0$. The two expansions follow from the corresponding expansions of $U_0$. Finally, the difference of two solutions satisfying the boundary conditions is a linear combination of $y$ and $U_0$, and must vanish; hence the solution is unique.
\end{proof}

Set
\begin{align*}
    y_R=\epsilon_R^{-\frac{n}{n+1}}x_R,\qquad
    V_R=V_0(y_R),\qquad U_R=L_RV_R.
\end{align*}
On the circle bundle $P$, write
\begin{align*}
    d\mu_P=\frac{\eta_0\wedge\omega_E^{n-1}}{(n-1)!}.
\end{align*}
For measurable functions $f$ and $h$ such that $fh\in L^1(M_R,\omega_R^n)$, define
\begin{align*}
    \langle f,h\rangle_R
    :=\int_{M_R}fh\,\frac{\omega_R^n}{n!}.
\end{align*}

\begin{lemma}
\label{l:URbd}
There exists a constant $C>0$, independent of $R$, such that
\begin{align*}
    |U_R|\leq C
\end{align*}
on $\{y_R\leq1\}$.
\end{lemma}

\begin{proof}
Denote $\nabla=\nabla_{g_R}$ and $\Delta=\Delta_{\omega_R}$.
On $\{y_R\leq1\}$, we have
\begin{align*}
    |\nabla\tau|^2\leq C\epsilon_R^{-1}\tau^{(n-1)/n},
    \qquad
    |\Delta\tau|\leq C\epsilon_R^{-1}\tau^{-1/n}.
\end{align*}
On the Tian--Yau region and the damage zone, these follow from the Tian--Yau asymptotics and Proposition~\ref{p:dzomega}. On the horn region, \eqref{e:gRform} gives $|d\tau|_{g_R}^2\leq2/\dot x_R$, while $\omega_R\geq x_R\omega_M$ and $dd^c\tau=\omega_M$ give $0<\Delta\tau\leq n/x_R$. The scale comparisons therefore give the same bounds there.

Since $\tau/R\asymp y_R^n$, differentiating the integral relation~\eqref{e:tauy} yields
\begin{align*}
    |\nabla y_R|^2\leq Cy_R^{1-n},\qquad
    |\Delta y_R|\leq Cy_R^{-n}.
\end{align*}
The equation for $V_0$ and $V_0'(0)=0$ give $|V_0'(y)|\leq Cy^n$ and $|V_0''(y)|\leq Cy^{n-1}$ for $0<y\leq1$. Hence
\begin{align*}
\begin{split}
    |U_R|
    &=\left|\frac12V_0''(y_R)|\nabla y_R|^2
      +V_0'(y_R)\Delta y_R-(n+1)V_0(y_R)\right|\\
    &\leq C\left(y_R^{n-1}|\nabla y_R|^2
      +y_R^n|\Delta y_R|+1\right)\leq C.
\end{split}
\end{align*}
\end{proof}

\begin{proposition}
\label{p:obsmode}
For all sufficiently large $R$, the functions $V_R$ and $U_R$ satisfy the following properties.
\begin{enumerate}
\item\label{obs:1} On $\{y_R\geq2\}$,
\begin{align*}
  \sum_{j=0}^3
  \left|y_R^jV_0^{(j)}(y_R)\right|
  \leq C y_R^{-(n+1)}\bigl(1+\log y_R\bigr),
\end{align*}
and
\begin{align*}
    |U_R|
    \leq C y_R^{-(n+1)}\bigl(1+\log y_R\bigr).
\end{align*}

\item\label{obs:2} For every $\delta>0$, we have
\begin{align*}
  V_R\in\mathcal F_R^{0,\beta},
\end{align*}
and
\begin{align*}
  \|V_R\|_{\mathcal F_R^{0,\beta}}\leq CR^\delta,
\end{align*}
where $C$ is independent of $R$.

\item\label{obs:3} For every $u\in\mathcal E_R^{2,\beta}$, the pairings below converge absolutely and
\begin{align}
\label{e:adjoint}
  \langle L_Ru,V_R\rangle_R
  =\langle u,U_R\rangle_R.
\end{align}

\item\label{obs:4} For every compact interval $I\Subset(0,\infty)$,
\begin{align*}
  \sup_{\{y_R\in I\}}|U_R-U_0(y_R)|
  \to0
  \qquad\text{as }R\to\infty.
\end{align*}

\item\label{obs:5} We have
\begin{align*}
  R^n\langle1,V_R\rangle_R
  &\to
  A_1
  :=c_n^n\Vol(P,d\mu_P)
  \int_0^\infty V_0(y)y^{n-1}\,dy<0,\\
  R^n\langle V_R,V_R\rangle_R
  &\to
  A_2
  :=c_n^n\Vol(P,d\mu_P)
  \int_0^\infty V_0(y)^2y^{n-1}\,dy>0.
\end{align*}
\end{enumerate}
\end{proposition}

\begin{proof}
For (1), we obtain the first estimate by differentiating the integral formula \eqref{eq:integral_formula_V_0}. Combined with the coefficient estimates for $L_R$, this also gives the stated estimate for $U_R$ on $\{y_R\geq2\}$.

For (2), the expansion of $V_0$ at zero and the estimates in (1) give uniform bounds for $V_R$ and $r_R|dV_R|_{g_R}$, and hence for its local $r_R$-scaled $C^{0,\beta}$ norms. Since $\ell_R^2\leq1$ and $w^{-1}=\tau^\delta\leq R^\delta$, (2) then follows from the definition of $\mathcal F_R^{0,\beta}$.

For (3), we apply Green's formula on the exhaustion $\{y_R<T\}$. By the estimates in (1) and the boundedness of $u$ and its first derivatives for fixed $R$, both pairings converge absolutely and the boundary term tends to zero as $T\to\infty$. Since $U_R=L_RV_R$, we obtain \eqref{e:adjoint}.

For (4), suppose that $y_R$ remains in a fixed compact subset of $(0,\infty)$. Then $\tau\asymp R$, and for large $R$ the point lies in the horn region, where
\begin{align*}
    L_R^0V_R=U_0(y_R).
\end{align*}
The claimed convergence then follows from the exponential comparison between $L_R$ and $L_R^0$.

For (5), on compact $y_R$-intervals the volume forms satisfy
\begin{align*}
    R^n\frac{\omega_R^n}{n!}
    \to
    c_n^ny^{n-1}\,dy\,d\mu_P.
\end{align*}
Indeed, for the horn model this holds with equality, since $x_R=(c_n/R)y_R$, and on compact $y_R$-intervals $\omega_R$ differs from the horn model by an error tending to zero. After multiplication by $R^n$, the contribution of every fixed compact subset of $X$ is $O(R^{-1})$. Moreover, $R^n\omega_R^n/n!\asymp y_R^{n-1}\,dy_R\,d\mu_P$ on the whole end, with constants independent of $R$. On $\{\tau\leq2R^\alpha\}$, this follows from the metric comparisons in Section~\ref{s:curv}. On $\{\tau>2R^\alpha\}$, we expand \eqref{e:omegaR} as in the proof of \eqref{eq:fhorn} and use $x_R/\dot x_R\leq n\tau$ to get $\omega_R^n/\omega_{\mH,\epsilon_R}^n=1+O\bigl((1+\tau)e^{-c\sqrt\tau}\bigr)$, while $R^n\omega_{\mH,\epsilon_R}^n/n!=c_n^ny_R^{n-1}\,dy_R\,d\mu_P$. Combined with the boundedness of $V_0$ near zero and the estimate in (1), this provides an integrable majorant at the two ends. Dominated convergence gives the limits, and the signs follow from $V_0<0$.
\end{proof}

\subsection{Uniform invertibility modulo the obstruction}

Recall the relations
\begin{align*}
    \epsilon_R&=\left(\frac{R}{c_n}\right)^{-\frac{n+1}{n}},
    \qquad R=c_n\epsilon_R^{-\frac{n}{n+1}},\\
    x_R&=t_{\epsilon_R}^{-1}\circ\tau,
    \qquad \tau=\int_0^{x_R}
    \frac{q^{n-1}}{q^{n+1}+\epsilon_R^n}\,dq,\\
    y_R&=\epsilon_R^{-\frac{n}{n+1}}x_R=\frac{R}{c_n}x_R,
    \qquad \frac{\tau}{R}=\frac1{c_n}\int_0^{y_R}
    \frac{q^{n-1}}{1+q^{n+1}}\,dq.
\end{align*}
Next, we define
\begin{align*}
    \mathcal E_{R,0}^{2,\beta}
    &=\left\{u\in\mathcal E_R^{2,\beta}:
    \langle u,U_R\rangle_R=0\right\},\\
    \mathcal F_{R,0}^{0,\beta}
    &=\left\{f\in\mathcal F_R^{0,\beta}:
    \langle f,V_R\rangle_R=0\right\}.
\end{align*}
By \eqref{e:adjoint}, for each $R\gg1$, $L_R$ maps $\mathcal E_{R,0}^{2,\beta}$ into $\mathcal F_{R,0}^{0,\beta}$. Conversely, if $f\in\mathcal F_{R,0}^{0,\beta}$ and $u=L_R^{-1}f$, then \eqref{e:adjoint} gives $\langle u,U_R\rangle_R=0$. Thus Proposition~\ref{p:Liniso} shows that
\begin{align}
\label{eq:L0iso}
    L_R:\mathcal E_{R,0}^{2,\beta}\to\mathcal F_{R,0}^{0,\beta}
\end{align}
is an isomorphism.

\begin{proposition}
\label{p:uniform}
Assume $0<\delta<1$. There exists a constant $C$, independent of $R$, such that for every $u\in\mathcal E_{R,0}^{2,\beta}$,
\begin{align*}
    \|u\|_{\mathcal E_R^{2,\beta}}
    \leq C\|L_Ru\|_{\mathcal F_R^{0,\beta}}.
\end{align*}
\end{proposition}

\begin{proof}
Suppose this is not true. Then there are a sequence $R_i\rightarrow\infty$ and functions $u_i\in\mathcal E_{R_i,0}^{2,\beta}$ such that
\begin{align}
    \|L_{R_i}u_i\|_{\mathcal F_{R_i}^{0,\beta}}\rightarrow0,
    \qquad
    \|u_i\|_{\mathcal E_{R_i}^{2,\beta}}=1.
    \label{eq:contraseq}
\end{align}
The Schauder estimate implies
\begin{align*}
    \|u_i\|_{\mathcal E_{R_i}^0}\geq c>0.
\end{align*}

By definition of $\|u_i\|_{\mathcal E_{R_i}^0}$, there is a point $p_i\in M_{R_i}$ such that one of the following holds:
\begin{align}
    \left|\frac{u_i(p_i)}{w(p_i)}\right|&\geq\frac c4, \quad \tau(p_i)<2\tau_*, \label{e:case1}\\
    \left|\frac{\bar u_i(p_i)}{w(p_i)}\right|&\geq\frac c4,
    \quad \tau(p_i)>\tau_*, \label{e:case2}\\
    \left|\frac{u_i^\perp(p_i)}{\theta_{R_i}(p_i)w(p_i)}\right|&\geq\frac c4,
    \quad \tau(p_i)>\tau_*. \label{e:case3}
\end{align}

\noindent \textbf{Case 1:} {Suppose the first inequality \eqref{e:case1} holds.} After passing to a subsequence, $p_i\rightarrow p_\infty\in X$. Since $w(p_i)\asymp1$, set $v_i=u_i/w(p_i)$. On every fixed compact subset of $X$,
\begin{align*}
    \omega_{R_i}=n^{1/n}\epsilon_{R_i}\omega_{\TY},
    \qquad
    \ell_{R_i}^2\asymp r_{R_i}^2\asymp\epsilon_{R_i}.
\end{align*}
Hence
\begin{align*}
    \left(\Delta_{\omega_{\TY}}-(n+1)n^{1/n}\epsilon_{R_i}\right)v_i
    =\frac{n^{1/n}\epsilon_{R_i}}{w(p_i)}L_{R_i}u_i
    \rightarrow0
\end{align*}
locally in $C^{0,\beta}$. The bound $\|u_i\|_{\mathcal E_{R_i}^{2,\beta}}=1$ gives uniform local $C^{2,\beta}$ bounds for $v_i$. Thus, after passing to a subsequence,
\begin{align*}
    v_i\rightarrow v_\infty,
    \qquad
    \Delta_{\omega_{\TY}}v_\infty=0,
    \qquad
    |v_\infty(p_\infty)|\geq\frac c4.
\end{align*}
Moreover, $|v_\infty|\leq C\tau^{-\delta}$. The maximum principle gives $v_\infty\equiv0$, a contradiction.

\medskip
\noindent \textbf{Case 2:} {Suppose the second inequality \eqref{e:case2} holds.} We can find a point $p_i'$ with $\tau(p_i')=\tau(p_i)>\tau_*$ such that
\begin{align*}
    |u_i(p_i')|\geq|\bar u_i(p_i)|.
\end{align*}

\begin{enumerate}
\item If $\tau(p_i)$ remains bounded, then the argument in Case~1 gives a contradiction.

\item If $\tau(p_i)\rightarrow\infty$ and $x_{R_i}(p_i)\geq {c}>0$, then
\begin{align*}
    d_{g_{R_i}}\left(p_i',\{\tau=2R_i^\alpha\}\right)\rightarrow\infty,
\end{align*}
and, by Subsection~\ref{ss:limits}, after passing to a subsequence, $(M_{R_i},g_{R_i},p_i')$ converges locally in $C^{1,\beta'}$, for some $\beta'\in(0,\beta)$, to either the cusp metric $(\mathcal M_{\cusp},\bm g_{\cusp})$ or complex hyperbolic space $(\mathbb{CH}^n,g_{\mathbb{CH}^n})$. Set $v_i=u_i/w(p_i)$. Then $|v_i(p_i')|\geq c/4$ and
\begin{align*}
    \left(\Delta_{\omega_{R_i}}-(n+1)\right)v_i
    =\frac{L_{R_i}u_i}{w(p_i)}\rightarrow0
\end{align*}
locally in $C^{0,\beta}$. By the local Schauder estimates, a subsequence converges to a bounded, non-zero function $v_\infty$ on the limit, where
\begin{align*}
    \Ric(\omega_\infty)=-(n+1)\omega_\infty,
    \qquad
    \left(\Delta_{\omega_\infty}-(n+1)\right)v_\infty=0.
\end{align*}
The Omori--Yau maximum principle implies $v_\infty=0$, a contradiction.

\item Suppose $\tau(p_i)\rightarrow\infty$ and $x_{R_i}(p_i)\rightarrow0$. Then
\begin{align*}
    R_i-\tau(p_i)\rightarrow\infty,
    \qquad
    \frac{x_{R_i}(p_i)}{\epsilon_{R_i}}\rightarrow\infty.
\end{align*}
Since $\tau\rightarrow\infty$ uniformly on every region on which $x_{R_i}/x_{R_i}(p_i)$ remains in a fixed compact subset of $(0,\infty)$, the proof of \eqref{e:averror} (with $\tau_*\rightarrow\infty$), together with \eqref{e:avbound} and \eqref{eq:contraseq}, gives
\begin{align*}
    \ell_{R_i}^2w^{-1}L_{R_i}^0\bar u_i\rightarrow0,
    \qquad
    \|\bar u_i\|_{C_{w,\ell;\,r}^{2,\beta}}\leq1,
\end{align*}
locally on such regions.

View $\bar u_i$ as a function of $x_{R_i}$. For $\zeta\in(C\epsilon_{R_i}/x_{R_i}(p_i),\infty)$, set
\begin{align*}
    \widetilde v_i(\zeta)
    =\frac{\bar u_i(\zeta x_{R_i}(p_i))}{w(p_i)}.
\end{align*}
If $q\in M_{R_i}$ satisfies $x_{R_i}(q)=\zeta x_{R_i}(p_i)$, then, by \eqref{e:tauy},
\begin{align*}
    \min\{1,\zeta^n\}
    \leq\frac{\tau(q)}{\tau(p_i)}
    \leq\max\{1,\zeta^n\}.
\end{align*}
In particular,
\begin{align*}
    |\widetilde v_i(\zeta)|\leq\max\{1,\zeta^{-n\delta}\},
    \qquad
    |\widetilde v_i(1)|\geq\frac c4.
\end{align*}

For any fixed compact interval $I=[A^{-1},A]\Subset(0,\infty)$, if $x_{R_i}(q)=\zeta x_{R_i}(p_i)$ with $\zeta\in I$, then
\begin{align*}
    A^{-\frac{n+1}{2}}
    \leq\frac{\ell_{R_i}(q)}{\ell_{R_i}(p_i)}
    \leq A^{\frac{n+1}{2}}.
\end{align*}
Together with the bound $\|\bar u_i\|_{C^{2,\beta}_{w,\ell;\,r}}\leq1$ from \eqref{e:split} and \eqref{eq:contraseq} and the comparability of $w(q)$ and $w(p_i)$ on $I$, this gives uniform local $C^{1,\beta}$ bounds for $\widetilde v_i$. Thus, after passing to a subsequence, $\widetilde v_i$ converges locally to a function $\widetilde v_\infty$ on $(0,\infty)$. In the $\zeta$-variable, the equation becomes
\begin{align*}
    \zeta^2\widetilde v_i''
    +(n+1)\frac{\zeta^{n+1}}
    {\zeta^{n+1}+\epsilon_{R_i}^n/x_{R_i}(p_i)^{n+1}}
    \left(\zeta\widetilde v_i'-\widetilde v_i\right)
    =o(1)
\end{align*}
locally on $(0,\infty)$. There are three subcases:

\begin{itemize}
\item If $\epsilon_{R_i}\ll x_{R_i}(p_i)\ll\epsilon_{R_i}^{\frac{n}{n+1}}$, then
\begin{align*}
    \frac{\epsilon_{R_i}^n}{x_{R_i}(p_i)^{n+1}}\rightarrow\infty,
    \qquad
    \zeta^2\widetilde v_\infty''=0.
\end{align*}
Thus $\widetilde v_\infty=c_1+c_2\zeta$. For every fixed $\zeta>0$, we have $\tau(q_i)/\tau(p_i)\rightarrow\zeta^n$, and hence $|\widetilde v_\infty(\zeta)|\leq\zeta^{-n\delta}$. Therefore $\widetilde v_\infty\equiv0$, a contradiction.

\item If $x_{R_i}(p_i)\asymp\epsilon_{R_i}^{\frac{n}{n+1}}$, then, after passing to a subsequence, set
\begin{align*}
    y_*:=\lim_{i\rightarrow\infty}
    \frac{x_{R_i}(p_i)}{\epsilon_{R_i}^{\frac{n}{n+1}}}
    \in(0,\infty).
\end{align*}
The limiting equation is
\begin{align*}
    \zeta^{1-n}\frac{d}{d\zeta}
    \left((\zeta^{n+1}+y_*^{-n-1})
    \frac{d\widetilde v_\infty}{d\zeta}\right)
    -(n+1)\widetilde v_\infty=0.
\end{align*}
Since $\widetilde v_\infty$ is bounded as $\zeta\rightarrow\infty$, we have $\widetilde v_\infty(\zeta)=cU_0(y_*\zeta)$ with $c\neq0$. Since $\langle u_i,U_{R_i}\rangle_{R_i}=0$, Lemma~\ref{l:orthlim} below gives $c=0$, a contradiction.

\item If $\epsilon_{R_i}^{\frac{n}{n+1}}\ll x_{R_i}(p_i)\ll1$, then
\begin{align*}
    \frac{\epsilon_{R_i}^n}{x_{R_i}(p_i)^{n+1}}\rightarrow0,
    \qquad
    \zeta^2\widetilde v_\infty''
    +(n+1)\zeta\widetilde v_\infty'
    -(n+1)\widetilde v_\infty=0.
\end{align*}
Thus $\widetilde v_\infty(\zeta)=c_1\zeta^{-(n+1)}+c_2\zeta$. Since
\begin{align*}
    |\widetilde v_\infty(\zeta)|
    \leq\max\{1,\zeta^{-n\delta}\}
\end{align*}
and $0<\delta<1$, we obtain $c_1=c_2=0$. Hence $\widetilde v_\infty\equiv0$, a contradiction.
\end{itemize}
\end{enumerate}

\medskip
\noindent\textbf{Case 3:} {Suppose the third inequality \eqref{e:case3} holds.} If $\tau(p_i)$ is bounded or $x_{R_i}(p_i)\geq c>0$, then $\theta_{R_i}(p_i)\asymp1$. We can find a point $p_i''$ with $\tau(p_i'')=\tau(p_i)$ and $|u_i^\perp(p_i)|\leq2|u_i(p_i'')|$, so
\begin{align*}
    \left|\frac{u_i(p_i'')}{w(p_i'')}\right|
    \geq\frac12\left|\frac{u_i^\perp(p_i)}{w(p_i)}\right|
    \geq c'.
\end{align*}
The arguments in Case~2(1) and Case~2(2) give a contradiction.

Now assume $\tau(p_i)\rightarrow\infty$ and $x_{R_i}(p_i)\rightarrow0$. Set
\begin{align*}
    v_i=\frac{u_i^\perp}{\theta_{R_i}(p_i)w(p_i)}.
\end{align*}
Then $|v_i(p_i)|\geq c/4$, and
\begin{align*}
    r_{R_i}(p_i)^2\asymp x_{R_i}(p_i)\rightarrow0,
    \qquad
    \theta_{R_i}(p_i)\rightarrow0.
\end{align*}
Since $\epsilon_{R_i}\ll x_{R_i}(p_i)\ll1$, the circle fibers of the rescaled metric $r_{R_i}(p_i)^{-2}g_{R_i}$ collapse. After passing to a subsequence,
\begin{align*}
    (M_{R_i},r_{R_i}(p_i)^{-2}g_{R_i},p_i)
    \longrightarrow E\times\mathbb R
\end{align*}
in the pointed Gromov--Hausdorff sense, with locally uniformly bounded curvature, as described in Subsection~\ref{ss:limits}. By \eqref{e:split} and \eqref{eq:contraseq}, $|\nabla v_i|\leq C$ with respect to $r_{R_i}(p_i)^{-2}g_{R_i}$; since the circle fibers have length tending to zero, the oscillation of $v_i$ on each fiber tends to zero. Moreover,
\begin{align*}
    \frac{r_{R_i}(p_i)}{\ell_{R_i}(p_i)}
    =\theta_{R_i}(p_i)^{1/2}\rightarrow0.
\end{align*}
Recall from the proof of Lemma~\ref{l:average} that
\begin{align*}
    \Delta_{\omega_{R_i}^0}
    =A_{R_i}\partial_{\rho\rho}+B_{R_i}\partial_\rho+\frac12\Delta_{\Sigma_\rho}.
\end{align*}
Let $t=(\rho-\rho(p_i))/r_{R_i}(p_i)$. In the variable $t$, the first-order coefficient of $r_{R_i}(p_i)^2\Delta_{\omega^0_{R_i}}$ satisfies, by \eqref{e:ODEest},
\begin{align*}
    r_{R_i}(p_i)\,|B_{R_i}|
    \leq C\,\frac{r_{R_i}(p_i)}{\ell_{R_i}(p_i)}\rightarrow0,
\end{align*}
while $A_{R_i}\asymp1$ and $r_{R_i}(p_i)|\partial_\rho A_{R_i}|\rightarrow0$ by Lemma~\ref{l:radODE}. Hence, after passing to a subsequence and rescaling $t$, we may assume that $A_{R_i}\rightarrow\frac12$ locally. Since $r_{R_i}(p_i)\rightarrow0$ and $r_{R_i}(p_i)^2/\theta_{R_i}(p_i)=\ell_{R_i}(p_i)^2$, we get $r_{R_i}(p_i)^2L_{R_i}v_i\rightarrow0$ locally from \eqref{e:averror}, \eqref{e:avbound} and \eqref{eq:contraseq}, where the zeroth-order term $(n+1)r_{R_i}(p_i)^2v_i$ tends to zero. By \eqref{e:split} and \eqref{eq:contraseq}, we have $|v_i|\leq\theta_{R_i}w/(\theta_{R_i}(p_i)w(p_i))$. Moreover, this ratio tends to $1$ locally uniformly in $t$, because $\ell_R|\partial_\rho\log(\theta_Rw)|\leq C$ and $r_{R_i}(p_i)/\ell_{R_i}(p_i)\rightarrow0$. As $\tau\rightarrow\infty$ on regions of bounded $t$-size, a subsequence of $v_i$ converges locally to a function $v_\infty$ on $E\times\mathbb R$ with $|v_\infty|\leq1$ and
\begin{align*}
    \frac12(\Delta_E+\partial_t^2)v_\infty=0,
    \qquad
    \int_Ev_\infty(\cdot,t)\,d\operatorname{vol}_{g_E}=0
    \quad\text{for every }t\in\mathbb R,
\end{align*}
where $\Delta_E$ is the Laplace--Beltrami operator of $g_E$. Here the mean-zero condition passes to the limit because the normalized slice measures converge to the normalized volume measure of $g_E$, and $v_i$ is asymptotically constant on the circle fibers. 
We now expand $v_\infty$ in eigenfunctions of $\Delta_E$. Boundedness on both ends of $\mathbb R$ forces every nonconstant mode to vanish, while the zero-average condition removes the constant mode. Therefore $v_\infty\equiv0$, which contradicts the inequality $|v_i(p_i)|\geq c/4$.
\end{proof}

The next lemma gives the orthogonality statement used in Case~2(3).

\begin{lemma}
\label{l:orthlim}
Assume $0<\delta<1$, $\|u_i\|_{\mathcal E_{R_i}^{2,\beta}}=1$,
\begin{align*}
    y_{R_i}(p_i)\rightarrow y_*\in(0,\infty),\qquad
    u_i\in\mathcal E_{R_i,0}^{2,\beta},
\end{align*}
and
\begin{align*}
    \frac{\bar u_i(\zeta x_{R_i}(p_i))}{w(p_i)}
    \rightarrow cU_0(y_*\zeta)
\end{align*}
locally uniformly on $(0,\infty)$. Then $c=0$.
\end{lemma}

\begin{proof}
Fix $A\geq2$ and set
\begin{align*}
    D_{i,A}=\{A^{-1}\leq y_{R_i}\leq A\}.
\end{align*}
By Proposition~\ref{p:obsmode}(\ref{obs:4}),
\begin{align*}
    \sup_{D_{i,A}}|U_{R_i}-U_0(y_{R_i})|
    \rightarrow0.
\end{align*}
The function $U_0(y_{R_i})$ is radial, while $u_i^\perp$ has zero average on every level set of $\tau$ with respect to $d\mu_0$. Hence
\begin{align*}
    \int_{D_{i,A}}u_i^\perp U_0(y_{R_i})
    \frac{(\omega_{R_i}^0)^n}{n!}=0.
\end{align*}
On $D_{i,A}$, the relative difference between the volume forms of $\omega_{R_i}$ and $\omega_{R_i}^0$ tends to zero exponentially. Therefore,
\begin{align}
    \frac{R_i^n}{w(p_i)}
    \left|
    \int_{D_{i,A}}u_i^\perp U_{R_i}
    \frac{\omega_{R_i}^n}{n!}
    \right|
    \rightarrow0.
    \label{eq:orthperp}
\end{align}
Here we also used $\|u_i\|_{\mathcal E_{R_i}^{2,\beta}}=1$, $y_{R_i}\asymp1$ on $D_{i,A}$, and
\begin{align*}
    R_i^n\Vol_{\omega_{R_i}}(D_{i,A})\leq C_A.
\end{align*}

It remains to control the two ends. Since $\|u_i\|_{\mathcal E_{R_i}^{2,\beta}}=1$, by \eqref{e:split} and $\theta_{R_i}\leq1$ we have $|u_i|\leq|\bar u_i|+|u_i^\perp|\leq2w$. Since $y_{R_i}(p_i)\asymp1$, \eqref{e:tauy} gives $\tau(p_i)\asymp R_i$, hence $w(p_i)\asymp R_i^{-\delta}$, and $\tau/R_i\asymp\min\{1,y_{R_i}^n\}$, so
\begin{align*}
    \frac{|u_i|}{w(p_i)}
    \leq C\max\{1,y_{R_i}^{-n\delta}\}.
\end{align*}
On $\{\tau\leq\tau_*\}$, we have
\begin{align*}
    \omega_{R_i}=n^{1/n}\epsilon_{R_i}\omega_{\TY},
    \qquad
    \epsilon_{R_i}^n\asymp R_i^{-(n+1)},
\end{align*}
and $|u_i|\leq2w\leq C$. By Lemma~\ref{l:URbd}, $|U_{R_i}|\leq C$. Therefore,
\begin{align}
    \frac{R_i^n}{w(p_i)}
    \int_{\{\tau\leq\tau_*\}}|u_iU_{R_i}|
    \frac{\omega_{R_i}^n}{n!}
    \leq CR_i^{\delta-1}\rightarrow0.
    \label{eq:orthTY}
\end{align}
On $\{\tau>\tau_*,\ y_{R_i}<A^{-1}\}$, $ \frac{|u_i|}{w(p_i)}\leq Cy_{R_i}^{-n\delta} $, and 
\begin{align}
    \frac{\omega_{R_i}^n}{n!}\asymp
    \frac{\omega_{\mH,\epsilon_{R_i}}^n}{n!}
    =\left(\frac{c_n}{R_i}\right)^n y^{n-1}\,dy\,d\mu_P,
    \label{eq:volhorn}
\end{align}
where $y=y_{R_i}$, by the estimates in Subsection~\ref{ss:est} and~\eqref{e:horny}. 
By Lemma~\ref{l:URbd}, $|U_{R_i}|\leq C$, so we obtain
\begin{align}
    \frac{R_i^n}{w(p_i)}
    \int_{\{\tau>\tau_*,\ y_{R_i}<A^{-1}\}}
    |u_iU_{R_i}|\frac{\omega_{R_i}^n}{n!}
    \leq C\int_0^{A^{-1}}y^{n-1-n\delta}\,dy
    \leq CA^{-n(1-\delta)}.
    \label{eq:orthsmall}
\end{align}
On the other hand, Proposition~\ref{p:obsmode}(\ref{obs:1}) gives
\begin{align*}
    |U_{R_i}|
    \leq Cy_{R_i}^{-(n+1)}(1+\log y_{R_i})
\end{align*}
on $\{y_{R_i}>A\}$. On $\{y_{R_i}>A\}$ we have $\tau\asymp R_i$, so by \eqref{e:gRform} the comparison in \eqref{eq:volhorn} also holds there. Consequently,
\begin{align}
    \frac{R_i^n}{w(p_i)}
    \int_{\{y_{R_i}>A\}}|u_iU_{R_i}|
    \frac{\omega_{R_i}^n}{n!}
    \leq C\int_A^\infty y^{-2}(1+\log y)\,dy
    \leq C\frac{1+\log A}{A}.
    \label{eq:orthlarge}
\end{align}

We have $\bar u_i/w(p_i)\rightarrow cU_0(y_{R_i})$ uniformly on $D_{i,A}$ and $R_i^n\omega_{R_i}^n/n!\rightarrow c_n^ny^{n-1}\,dy\,d\mu_P$ there (see the proof of Proposition~\ref{p:obsmode}(\ref{obs:5})). Combining these limits with \eqref{eq:orthperp}, \eqref{eq:orthTY}, \eqref{eq:orthsmall}, \eqref{eq:orthlarge} and $\langle u_i,U_{R_i}\rangle_{R_i}=0$, and letting $i\rightarrow\infty$, we obtain
\begin{align*}
    \left|c\,c_n^n\Vol(P,d\mu_P)\int_{A^{-1}}^AU_0(y)^2y^{n-1}\,dy\right|
    \leq C\left(A^{-n(1-\delta)}+\frac{1+\log A}{A}\right).
\end{align*}
Letting $A\rightarrow\infty$, we obtain
\begin{align*}
    c\,c_n^n\Vol(P,d\mu_P)\int_0^\infty U_0(y)^2y^{n-1}\,dy=0,
\end{align*}
hence $c=0$.
\end{proof}

\section{Nonlinear estimate and completion of the proof}
\label{s:nonlin}

We now perturb the approximate metric to an exact negative K\"ahler--Einstein metric. Since the inverse of the linearized operator is uniform only after projecting away from the one-dimensional obstruction, we first solve the Monge--Amp\`ere equation modulo this obstruction and then remove it by varying the additive constant in the Ricci potential.

\subsection{The nonlinear Monge--Amp\`ere equation}
Define the normalized Ricci potential
\begin{align*}
    f_R
    =- \log\left(
      \frac{ \omega_R^n }{n\epsilon_R^n\Vol_{\Omega_X}}
      \right)
    +(n+1)\psi_R.
\end{align*}
Then
\begin{align*}
    dd^cf_R
    =
    \Ric(\omega_R)+(n+1)\omega_R.
\end{align*}
For a real-valued function $u$ satisfying $\omega_R+dd^cu>0$, set $\omega_{R,u}=\omega_R+dd^cu$ and define
\begin{align*}
    \mathcal M_R(u)
    :=
    \log\frac{(\omega_R+dd^cu)^n}{\omega_R^n}
    -(n+1)u.
\end{align*}
Since
\begin{align*}
    \Ric(\omega_{R,u})-\Ric(\omega_R)
    =
    -dd^c\log\frac{\omega_{R,u}^n}{\omega_R^n},
\end{align*}
we have
\begin{align*}
    \Ric(\omega_{R,u})+(n+1)\omega_{R,u}
    =
    -dd^c\bigl(\mathcal M_R(u)-f_R\bigr).
\end{align*}
Thus it is enough to find $u$ and a constant $c$ such that
\begin{align*}
    \mathcal M_R(u)
    =
    f_R+c.
\end{align*}
Equivalently,
\begin{align*}
    (\omega_R+dd^cu)^n
    =e^{(n+1)u + f_R +c}\omega^n_R.
\end{align*}
Let $\Pi_R$ denote the projection onto $\mathcal F_{R,0}^{0,\beta}$ along $V_R$, that is, for $h\in\mathcal F_R^{0,\beta}$,
\begin{align*}
    \Pi_R(h)
    =h-\frac{\langle h,V_R\rangle_R}
    {\langle V_R,V_R\rangle_R}V_R.
\end{align*}
Let $0<\delta<1$, which will be chosen small later. 
\begin{lemma}
There is a constant $C$, independent of $R\gg1$, such that for every $h\in\mathcal F_R^{0,\beta}$,
\begin{align}
\label{e:pairloss}
    |\langle h,V_R\rangle_R|
    &\leq C R^{-n+\frac1n}\|h\|_{\mathcal F_R^{0,\beta}}.\\
\label{e:projloss}
    \|\Pi_R(h)\|_{\mathcal F_R^{0,\beta}}
    &\leq C R^{\frac1n+\delta}\|h\|_{\mathcal F_R^{0,\beta}},\\
 \label{e:projone}
    \|\Pi_R(1)\|_{\mathcal F_R^{0,\beta}}
    &\leq CR^\delta.
\end{align}
\end{lemma}

\begin{proof}
By the definition of the norm,
\begin{align*}
    |h|\leq \ell_R^{-2}w\|h\|_{\mathcal F_R^{0,\beta}}.
\end{align*}
We claim that
\begin{align*}
    \int_{M_R}\ell_R^{-2}w|V_R|\,\frac{\omega_R^n}{n!}
    \leq CR^{-n+\frac1n}.
\end{align*}
Indeed, on the compact set $K$ of Theorem~\ref{t:TY}, where the slice coordinates are not available, we have $\omega_R=n^{1/n}\epsilon_R\omega_{\TY}$, $y_R\asymp R^{-1/n}$, $\ell_R^{-2}\asymp R^{(n+1)/n}$, $w\asymp1$ and $|V_R|\leq C$; since $\Vol_{\omega_R}(K)\asymp\epsilon_R^n\asymp R^{-(n+1)}$, the integral over $K$ is $O(R^{-n+\frac1n})$. On $\{y_R\leq1\}\setminus K$ we have $\tau\asymp Ry_R^n$, $\ell_R^2\asymp y_R^{n+1}$ and, as in the proof of Proposition~\ref{p:obsmode}(\ref{obs:5}), $\omega_R^n/n!\asymp R^{-n}y_R^{n-1}\,dy_R\,d\mu_P$. Since $\tau$ is bounded below on $M_R$, we have $y_R\geq C^{-1}R^{-1/n}$, so the integral over $\{y_R\leq1\}\setminus K$ is bounded by
\begin{align*}
    CR^{-n-\delta}\int_{C^{-1}R^{-1/n}}^1y^{-2-n\delta}\,dy\leq CR^{-n+\frac1n}.
\end{align*}
On $\{y_R\geq1\}$ the integral is $O(R^{-n-\delta})$ by Proposition~\ref{p:obsmode}(\ref{obs:1}). This proves \eqref{e:pairloss}.

Moreover, by Proposition~\ref{p:obsmode}, we have
\begin{align*}
    \langle V_R,V_R\rangle_R\asymp R^{-n},
    \qquad
    \|V_R\|_{\mathcal F_R^{0,\beta}}\leq CR^\delta.
\end{align*}
This immediately gives
\begin{align*}
    \left\|
    \frac{\langle h,V_R\rangle_R}
    {\langle V_R,V_R\rangle_R}V_R
    \right\|_{\mathcal F_R^{0,\beta}}
    \leq CR^{\frac1n+\delta}\|h\|_{\mathcal F_R^{0,\beta}},
\end{align*}
which, together with the triangle inequality, proves \eqref{e:projloss}. Finally, since $\langle1,V_R\rangle_R/\langle V_R,V_R\rangle_R$ is uniformly bounded and both $1$ and $V_R$ have $\mathcal F_R^{0,\beta}$-norm bounded by $CR^\delta$,
we obtain the last estimate.
\end{proof}

We next estimate the normalized Ricci potential in the target norm. The additional estimate of its pairing with $V_R$ will be used to remove the one-dimensional obstruction.
\begin{lemma}
\label{l:fest}
There is a constant $C$, independent of $R\gg1$, such that
\begin{align}
\label{eq:fnorm}
    \|f_R\|_{\mathcal F_R^{0,\beta}}
    \leq
    C R^{-\frac{2(n+1)}n(1-\alpha)+\delta\alpha},
\end{align}
and
\begin{align}
\label{lfesteq2}
    |\langle f_R,V_R\rangle_R|
    \leq
    CR^{-\frac{(n+1)^2}{n}
    +\frac{2(n+1)}n\alpha+\delta\alpha}.
\end{align}
\end{lemma}
\begin{proof}
Since \eqref{lfesteq2} follows from \eqref{eq:fnorm} and \eqref{e:pairloss}, it suffices to prove~\eqref{eq:fnorm}.
We estimate $f_R$ on the Tian--Yau region, the damage zone, and the horn region. On $\{\tau<1.1R^\alpha\}$,
\begin{align*}
    f_R=(n+1)n^{1/n}\epsilon_R\psi_{\TY},\qquad
    \ell_R^2\asymp\epsilon_R\tau^{(n+1)/n}.
\end{align*}
Theorem~\ref{t:TY} and the fact that $\psi_{\Cal}$ is radial with $|\psi_{\Cal}|+\ell_R|\partial_\rho\psi_{\Cal}|\leq C\tau^{(n+1)/n}$, with H\"older differences taken at scale $r_R\leq\ell_R$, give
\begin{align*}
    |f_R(p)|+r_R(p)^\beta
    [\widetilde f_R]_{C^{0,\beta}(\widetilde B_{\kappa r_R(p)}(\tilde p))}
    \leq C\epsilon_R\tau(p)^{(n+1)/n}.
\end{align*}
Consequently,
\begin{align}
    \label{eq:fTY}
    \|f_R\|_{\mathcal F_R^{0,\beta}(\{\tau<R^\alpha\})}
    \leq C\epsilon_R^2
    \sup_{\tau<R^\alpha}\tau^{2(n+1)/n+\delta} \leq CR^{-\frac{2(n+1)}n(1-\alpha)+\delta\alpha}.
\end{align}

On the damage zone, write $\widehat\omega_R=n^{1/n}\epsilon_R\omega_{\TY}$.
Since $\omega_{\TY}^n=\operatorname{Vol}_{\Omega_X}$,
\begin{align*}
    f_R={}&-\log\frac{\omega_R^n}{\widehat\omega_R^n}
    +(n+1)(\psi_R-n^{1/n}\epsilon_R\psi_{\TY})
    +(n+1)n^{1/n}\epsilon_R\psi_{\TY}.
\end{align*}
By \eqref{e:omclose}, the first term is $O(y_R^{n+1})$ in the scaled $C^{0,\beta}$ norm; by \eqref{e:pot1}, \eqref{e:pot2} and Theorem~\ref{t:TY}, the second term is $O(y_R^{2n+2})$, and the last term is $O(\epsilon_R\tau^{(n+1)/n})=O(y_R^{n+1})$, both in the same norm.
Thus
\begin{align*}
    |f_R(p)|+r_R(p)^\beta
    [\widetilde f_R]_{C^{0,\beta}(\widetilde B_{{\kappa}r_R(p)}(\tilde p))}
    \leq Cy_R(p)^{n+1}.
\end{align*}
Using $\ell_R^2\asymp y_R^{n+1}$ and $w^{-1}\asymp R^{\alpha\delta}$ on this region, we obtain
\begin{align}
    \label{eq:fdz}
    \|f_R\|_{\mathcal F_R^{0,\beta}(\mathcal A_R)}
    \leq CR^{-\frac{2(n+1)}n(1-\alpha)+\delta\alpha}.
\end{align}

On $\{\tau>1.9R^\alpha\}$, we use \eqref{e:omegaR} to expand the volume form to obtain the identity
\begin{align*}
    e^{-f_R}
    =\frac{d\tau\wedge d^c_J\tau\wedge\omega_M^{n-1}}
           {\operatorname{Vol}_{\Omega_X}}
    +\frac{x_R^n}{n(x_R^{n+1}+\epsilon_R^n)}
      \frac{\omega_M^n}{\operatorname{Vol}_{\Omega_X}}.
\end{align*}
By \eqref{CM0vol} and Theorem~\ref{t:TY} the first volume ratio is $1+O(e^{-c\sqrt\tau})$, and from the proof of Lemma~\ref{l:modcmp}, the second volume ratio is $O(e^{-c\sqrt\tau})$; both error terms satisfy the same bounds in $C^{0,\beta}$ with respect to $g_{\mathrm{cyl}}$.
The coefficient of the second term satisfies
\begin{align*}
    \frac{x_R^n}{x_R^{n+1}+\epsilon_R^n}\leq n\tau,
\end{align*}
with the same bound for its $C^{0,\beta}$ norm.
Since $\tau>1.9R^\alpha$, powers of $R$ are bounded by powers of $\tau$, so the scaled $C^{0,\beta}$ norms with respect to $g_R$ are at most $C\tau^N$ times those with respect to $g_{\mathrm{cyl}}$. Absorbing $\tau^N$ by decreasing $c$, we obtain
\begin{align}
    |f_R(p)|+r_R(p)^\beta
    [\widetilde f_R]_{C^{0,\beta}(\widetilde B_{{\kappa}r_R(p)}(\tilde p))}
    &\leq Ce^{-c\sqrt{\tau(p)}},\\
    \label{eq:fhorn}
    \|f_R\|_{\mathcal F_R^{0,\beta}(\{\tau>2R^\alpha\})}
    &\leq CR^\delta e^{-cR^{\alpha/2}}.
\end{align}
Since $\chi=1$ on $(-\infty,1.1]$ and $\chi=0$ on $[1.9,\infty)$, the balls $\widetilde B_{\kappa r_R(p)}(\tilde p)$ used above stay in the regions where the corresponding formulas for $f_R$ hold. Hence \eqref{eq:fTY}, \eqref{eq:fdz} and \eqref{eq:fhorn} prove~\eqref{eq:fnorm}.
\end{proof}

\subsection{The nonlinear estimate}

Set
\begin{align*}
    \mathcal N_R(u)=\mathcal M_R(u)-L_Ru,
\end{align*}
where $L_R=\Delta_{\omega_R}-(n+1)$.

For a real-valued function $u$, let $\omega_R^{-1}dd^cu$ denote the endomorphism of $T^{1,0}M_R$ given in local holomorphic coordinates by $(\omega_R^{-1}dd^cu)^i{}_j=g_R^{i\bar k}\partial_j\partial_{\bar k}u$; in a local $\omega_R$-unitary frame it is a Hermitian matrix. For an endomorphism $A$ of $T^{1,0}M_R$ we write $|A|=\sqrt{\operatorname{tr}(A^*A)}$, where $A^*$ is the adjoint with respect to $g_R$. We first prove the following uniform Hessian estimate, which is needed to estimate $\mathcal N_R$.

\begin{lemma}
\label{l:hess}
There is a constant $C$, independent of $R$, such that for every $u\in\mathcal E_R^{2,\beta}$ and every $p\in M_R$,
\begin{align}
\begin{split}
\label{e:hessest}
\left|\omega_R^{-1}dd^cu(p)\right|
    +r_R(p)^\beta
    \left[
      \widetilde{\omega_R^{-1}dd^cu}
    \right]_{C^{0,\beta}
    (\widetilde B_{{\kappa}r_R(p)}(\tilde p))} &\leq
   \left| \nabla^2 u(p)\right|
    +r_R(p)^\beta
    \left[
      \widetilde{\nabla^2 u}
    \right]_{C^{0,\beta}
    (\widetilde B_{{\kappa}r_R(p)}(\tilde p))}  \\
&    \leq
    C\ell_R(p)^{-2}w(p)\|u\|_{\mathcal E_R^{2,\beta}}.
\end{split}
\end{align}
\end{lemma}
\begin{proof}
Let $\nabla^0$ denote the Levi-Civita connection of the model metric $g_R^0$.
By the Calabi ansatz, $g_R^0=a_Rx_Rg_E+b_R\bigl(\frac{\dot x_R}{2}d\tau^2+2\dot x_R(d_{J_0}^c\tau)^2\bigr)$ on the end, with $a_R,b_R$ as in the proof of Lemma~\ref{l:radODE}; this reduces to \eqref{e:gR0form} where $\tau>2R^\alpha$. The bounds for $a_R,b_R$ and their first two $D$-derivatives give
\begin{align}
\label{eq:rhomodel}
    |d\rho|_{g_R^0}\leq C,\qquad
    |\nabla^0d\rho|_{g_R^0}\leq C\ell_R^{-1},\qquad
    |(\nabla^0)^2d\rho|_{g_R^0}\leq C\ell_R^{-2}.
\end{align}
The same bounds hold for $g_R$ and its Levi-Civita connection $\nabla$, by Theorem~\ref{t:TY} on $\{\tau\leq R^\alpha\}$ and by \eqref{e:modcmp} on $\{\tau>R^\alpha,\ x_R\leq1\}$, since $\ell_R^2/r_R^2\leq C\tau$. Since $r_R\leq\ell_R$, we obtain, for $p\in\{\tau>\tau_*/2\}$ and with tensors lifted to $\widetilde B_{\kappa r_R(p)}(\tilde p)$,
\begin{align}
\label{e:rhoest}
\begin{split}
    &\sup_{\widetilde B_{\kappa r_R(p)}(\tilde p)}|d\rho|+r_R(p)^\beta[d\rho]_{C^{0,\beta}(\widetilde B_{\kappa r_R(p)}(\tilde p))}\\
    &+\ell_R(p)\Bigl(\sup_{\widetilde B_{\kappa r_R(p)}(\tilde p)}|\nabla d\rho|
          +r_R(p)^\beta[\nabla d\rho]_{C^{0,\beta}(\widetilde B_{\kappa r_R(p)}(\tilde p))}\Bigr)\leq C.
\end{split}
\end{align}
For $x_R\geq1/2$, where $r_R$ and $\ell_R$ are comparable to $1$, \eqref{e:rhoest} is a direct consequence of \eqref{e:rhoend}.

We now prove \eqref{e:hessest}. The first inequality follows since $\omega_R^{-1}dd^cu$ is a component of $\nabla^2u$. For a function $v$, write
\begin{align*}
    Q_v(p)=|\nabla^2v(p)|+r_R(p)^\beta[\widetilde{\nabla^2v}]_{C^{0,\beta}(\widetilde B_{\kappa r_R(p)}(\tilde p))}.
\end{align*}
It remains to show that $Q_u(p)\leq C\ell_R(p)^{-2}w(p)\|u\|_{\mathcal E_R^{2,\beta}}$.

If $\tau(p)\leq\tau_*$, then $B^{g_R}_{\kappa r_R(p)}(p)\subset\{\tau<2\tau_*\}$. Since $\ell_R\asymp r_R$ there, the definition of $\mathcal E_R^{2,\beta}$ gives
\begin{align*}
    Q_u(p)\leq r_R(p)^{-2}w(p)\|u\|_{\mathcal E_R^{2,\beta}}\leq C\ell_R(p)^{-2}w(p)\|u\|_{\mathcal E_R^{2,\beta}}.
\end{align*}

If $\tau(p)>\tau_*$, then $B^{g_R}_{\kappa r_R(p)}(p)\subset\{\tau>\tau_*/2\}$, and we write $u=\bar u+u^\perp$, so that $Q_u\leq Q_{\bar u}+Q_{u^\perp}$. Similarly, $Q_{u^\perp}(p)\leq r_R(p)^{-2}\theta_R(p)w(p)\|u\|_{\mathcal E_R^{2,\beta}}=\ell_R(p)^{-2}w(p)\|u\|_{\mathcal E_R^{2,\beta}}$. For $\bar u$, we have
\begin{align*}
    \nabla^2\bar u
    =(\partial_{\rho\rho}\bar u)\,d\rho\otimes d\rho
      +(\partial_\rho\bar u)\nabla d\rho.
\end{align*}
By \eqref{e:split} and the definition of the radial norm, the quantities $|\partial_{\rho\rho}\bar u|$, $\ell_R^{-1}|\partial_\rho\bar u|$ and $r_R^\beta[\partial_{\rho\rho}\bar u]$ are all bounded by $C\ell_R^{-2}w\|u\|_{\mathcal E_R^{2,\beta}}$. Moreover, $|d\rho|\leq C$, and $\ell_R$, $w$ vary by bounded factors on the ball. Hence the product rule for H\"older seminorms and \eqref{e:rhoest} give $Q_{\bar u}(p)\leq C\ell_R(p)^{-2}w(p)\|u\|_{\mathcal E_R^{2,\beta}}$.
\end{proof}

\begin{lemma}
There is a constant $c_0>0$, independent of $R$, such that if
\begin{align}
\label{e:u1u2}
    \epsilon_R^{-1}
    \bigl(\|u_1\|_{\mathcal E_R^{2,\beta}}+\|u_2\|_{\mathcal E_R^{2,\beta}}\bigr)
    \leq c_0,
\end{align}
then $\omega_R+dd^cu_j$ is K\"ahler for $j=1,2$, and
\begin{align}
\label{e:NLdiff}
    \|\mathcal N_R(u_1)-\mathcal N_R(u_2)\|_{\mathcal F_R^{0,\beta}}
    \leq
    C\epsilon_R^{-1}
    \bigl(\|u_1\|_{\mathcal E_R^{2,\beta}}+\|u_2\|_{\mathcal E_R^{2,\beta}}\bigr)
    \|u_1-u_2\|_{\mathcal E_R^{2,\beta}}.
\end{align}
Moreover,
\begin{align}
\label{e:NLpair}
    |\langle\mathcal N_R(u_1),V_R\rangle_R|
    \leq C\epsilon_R^{n-2}\|u_1\|_{\mathcal E_R^{2,\beta}}^2.
\end{align}
\end{lemma}

\begin{proof}
For a Hermitian matrix $A$ with $|A|<1$, set $\Phi(A)=\log\det(I+A)-\operatorname{tr}A$. Then $\Phi$ is smooth, $\Phi(0)=0$ and $d\Phi(0)=0$, so for Hermitian matrices $A$ and $B$ with $|A|+|B|\leq\frac12$,
\begin{align*}
|\Phi(A)-\Phi(B)|
    \leq C(|A|+|B|)|A-B|.
\end{align*}
Writing $A_j=\omega_R^{-1}dd^cu_j$, we have $\mathcal N_R(u_j)=\Phi(A_j)$, since $\Delta_{\omega_R}u_j=\operatorname{tr}A_j$.

By Lemma~\ref{l:hess}, \eqref{e:hessest} holds for $u_1$, $u_2$ and $u_1-u_2$.
Since $x_R\geq\epsilon_R$ and $\tau>1/2$, we have $\ell_R^2\geq\epsilon_R/(1+\epsilon_R)$ and therefore
\begin{align}
\label{e:ellwt}
    \sup_{M_R}\ell_R^{-2}w\leq C\epsilon_R^{-1},
\end{align}
so, by \eqref{e:hessest}, $|A_j|\leq C\epsilon_R^{-1}\|u_j\|_{\mathcal E_R^{2,\beta}}$. Hence $|A_1|+|A_2|\leq1/2$ under the assumption \eqref{e:u1u2} for sufficiently small $c_0$. In particular, $\omega_R+dd^cu_j$ is K\"ahler for $j=1,2$.
Hence, by \eqref{e:hessest} and \eqref{e:ellwt},
\begin{align*}
    \ell_R^2w^{-1}|\mathcal N_R(u_1)-\mathcal N_R(u_2)|
    &\leq C\ell_R^2w^{-1}
    \bigl(|A_1|+|A_2|\bigr)|A_1-A_2| \\
    &\leq C \epsilon_R^{-1}
    \bigl(\|u_1\|_{\mathcal E_R^{2,\beta}}+\|u_2\|_{\mathcal E_R^{2,\beta}}\bigr)
    \|u_1-u_2\|_{\mathcal E_R^{2,\beta}},
\end{align*}
which is the weighted $C^0$ part of \eqref{e:NLdiff}. The same argument, using the H\"older part of \eqref{e:hessest}, gives the bound for the scaled H\"older seminorm.

Taking $u_2=0$ and using \eqref{e:pairloss}, we obtain
\begin{align*}
    |\langle\mathcal N_R(u_1),V_R\rangle_R|
    &\leq
    CR^{-n+\frac1n}\epsilon_R^{-1}
    \|u_1\|_{\mathcal E_R^{2,\beta}}^2
    \leq C\epsilon_R^{n-2}\|u_1\|_{\mathcal E_R^{2,\beta}}^2,
\end{align*}
which proves \eqref{e:NLpair}.
\end{proof}

\subsection{Solving the equation and removing the obstruction}
We can now complete the proof of the following result.
\begin{theorem}
\label{t:NLsolve}
For every $\gamma>0$, the parameters $\alpha,\delta>0$ may be chosen sufficiently small so that, for all sufficiently large $R$, there are a smooth bounded function $u_R$ on $M_R$ and a constant $c_R$ such that the metric $\widetilde\omega_R=\omega_R + d d^c u_R$ is K\"ahler,
\begin{align*}
    \mathcal M_R(u_R)=f_R+c_R,
\end{align*}
and
\begin{align*}
    \Ric(\widetilde\omega_R)+(n+1)\widetilde\omega_R=0.
\end{align*}
Moreover, letting $\widetilde g_R$ denote the Riemannian metric associated to $\widetilde\omega_R$, we have
\begin{align}
\label{e:exact}
    \lim_{R \to \infty} R^{1 - \gamma}   \sup_{M_R}
       \left|\widetilde g_R-g_R\right|_{g_R}=0.
\end{align}
\end{theorem}
\begin{proof}
Set
\begin{align*}
    G_R
    :=\bigl(L_R|_{\mathcal E_{R,0}^{2,\beta}}\bigr)^{-1}
    :\mathcal F_{R,0}^{0,\beta}\to\mathcal E_{R,0}^{2,\beta}.
\end{align*}
By \eqref{eq:L0iso} and Proposition~\ref{p:uniform}, $G_R$ is well defined and
\begin{align*}
    \|G_R\|\leq C
\end{align*}
with $C$ independent of $R$.

Fix $\gamma>0$. For $\alpha,\delta>0$ sufficiently small, choose $\nu>2+1/n-\gamma$ such that
\begin{align}
\label{e:nupower}
    \max\left\{
    1+\frac2n+\delta,
    \left(\frac32-\alpha\right)\frac{n+1}{n}
    -\frac{\delta\alpha}{2}
    \right\}
    <\nu<
    \frac{2(n+1)}n(1-\alpha)
    -\frac1n-\delta(1+\alpha).
\end{align}
For a constant $c$, consider the fixed-point equation
\begin{align*}
    u=G_R\Pi_R\bigl(c+f_R-\mathcal N_R(u)\bigr).
\end{align*}
Let
\begin{align*}
    \mathfrak B_R
    =\left\{u\in\mathcal E_{R,0}^{2,\beta}:
    \|u\|_{\mathcal E_R^{2,\beta}}\leq R^{-\nu}\right\}
\end{align*}
and define
\begin{align*}
    \mathfrak F_{R,c}(u)
    =G_R\Pi_R\bigl(c+f_R-\mathcal N_R(u)\bigr).
\end{align*}
Assume
\begin{align*}
    |c|
    \leq
    AR^{-2-\frac1n+\frac{2(n+1)}n\alpha+\delta\alpha},
\end{align*}
where $A$ is a fixed constant.  Lemma~\ref{l:fest}, \eqref{e:projloss} and \eqref{e:projone}  give
\begin{align*}
    \|\mathfrak F_{R,c}(0)\|_{\mathcal E_R^{2,\beta}}
    &=\|G_R\Pi_R(c+f_R)\|_{\mathcal E_R^{2,\beta}} \\
    &\leq C\left(
    |c|\|\Pi_R(1)\|_{\mathcal F_R^{0,\beta}}
    +\|\Pi_R(f_R)\|_{\mathcal F_R^{0,\beta}}\right) \\
    &\leq C\left(
    AR^{-2-\frac1n+\frac{2(n+1)}n\alpha+\delta\alpha+\delta}
    +R^{-\frac{2(n+1)}n(1-\alpha)+\frac1n+\delta(1+\alpha)}
    \right) \\
    &=C(A+1)R^{-\frac{2(n+1)}n(1-\alpha)+\frac1n+\delta(1+\alpha)}
    \leq\frac12R^{-\nu}
\end{align*}
for all sufficiently large $R$. For $u_1,u_2\in\mathfrak B_R$, we have $\epsilon_R^{-1}(\|u_1\|_{\mathcal E_R^{2,\beta}}+\|u_2\|_{\mathcal E_R^{2,\beta}})\leq CR^{\frac{n+1}n-\nu}$, so~\eqref{e:u1u2} holds for $R$ large since $\nu>\frac{n+1}n$ by \eqref{e:nupower}. Hence \eqref{e:NLdiff} and \eqref{e:projloss} give
\begin{align*}
    \|\mathfrak F_{R,c}(u_1)-\mathfrak F_{R,c}(u_2)\|_{\mathcal E_R^{2,\beta}}
    &\leq
    CR^{\frac1n+\delta}\epsilon_R^{-1}
    \bigl(\|u_1\|_{\mathcal E_R^{2,\beta}}+\|u_2\|_{\mathcal E_R^{2,\beta}}\bigr)
    \|u_1-u_2\|_{\mathcal E_R^{2,\beta}}\\
    &\leq
    CR^{1+\frac2n+\delta-\nu}
    \|u_1-u_2\|_{\mathcal E_R^{2,\beta}}.
\end{align*}
By \eqref{e:nupower}, the last coefficient tends to zero. In particular, for $u\in\mathfrak B_R$ and $R$ sufficiently large,
\begin{align*}
    \|\mathfrak F_{R,c}(u)\|_{\mathcal E_R^{2,\beta}}
    \leq\|\mathfrak F_{R,c}(0)\|_{\mathcal E_R^{2,\beta}}
    +\frac12\|u\|_{\mathcal E_R^{2,\beta}}
    \leq R^{-\nu}.
\end{align*}
Hence $\mathfrak F_{R,c}$ is a contraction from $\mathfrak B_R$ to itself. The Banach fixed-point theorem gives a unique fixed point $u_c\in\mathfrak B_R$, depending continuously on $c$.

Since $u_c\in\mathcal E_{R,0}^{2,\beta}$, there is a unique number $\lambda_R(c)$ such that
\begin{align*}
    c+f_R-\mathcal N_R(u_c)-L_Ru_c
    =\lambda_R(c)V_R.
\end{align*}
The function $\lambda_R(c)$ is continuous. Taking the inner product with $V_R$ and using \eqref{e:adjoint},
\begin{align*}
    \langle L_Ru_c,V_R\rangle_R
    =\langle u_c,U_R\rangle_R=0,
\end{align*}
we obtain
\begin{align*}
    \lambda_R(c)\langle V_R,V_R\rangle_R
    =c\langle1,V_R\rangle_R
    +\langle f_R-\mathcal N_R(u_c),V_R\rangle_R.
\end{align*}
The estimate \eqref{e:NLpair}, Lemma~\ref{l:fest}, and $\|u_c\|_{\mathcal E_R^{2,\beta}}\leq R^{-\nu}$ give
\begin{align*}
    |\langle f_R-\mathcal N_R(u_c),V_R\rangle_R|
    &\leq
    C\left(
    R^{-\frac{(n+1)^2}{n}
    +\frac{2(n+1)}n\alpha+\delta\alpha}
    +\epsilon_R^{n-2}R^{-2\nu}
    \right)\\
    &\leq
    2C
    R^{-\frac{(n+1)^2}{n}
    +\frac{2(n+1)}n\alpha+\delta\alpha}.
\end{align*}
The second inequality follows from the lower bound for $\nu$ in \eqref{e:nupower}. Since $-\langle1,V_R\rangle_R\asymp R^{-n}$, there is a fixed constant $C_0$ such that
\begin{align*}
    |\langle f_R-\mathcal N_R(u_c),V_R\rangle_R|
    \leq -C_0R^{-2-\frac1n+\frac{2(n+1)}n\alpha+\delta\alpha}
    \langle1,V_R\rangle_R.
\end{align*}
Choosing $A>C_0$ independent of $R$, we obtain
\begin{align*}
    \lambda_R\left(
    AR^{-2-\frac1n+\frac{2(n+1)}n\alpha+\delta\alpha}
    \right)<0,\qquad
    \lambda_R\left(
    -AR^{-2-\frac1n+\frac{2(n+1)}n\alpha+\delta\alpha}
    \right)>0.
\end{align*}
It follows that there is a number $c_R$ in this interval such that $\lambda_R(c_R)=0$. Setting $u_R=u_{c_R}$, we have
\begin{align*}
    \mathcal M_R(u_R)=f_R+c_R.
\end{align*}

Set $\widetilde\omega_R=\omega_R+dd^cu_R$, and let $\widetilde g_R$ be its associated Riemannian metric. By \eqref{e:hessest} and~\eqref{e:ellwt},
\begin{align*}
    \sup_{M_R}|\omega_R^{-1}dd^cu_R|
    \leq C\epsilon_R^{-1}R^{-\nu}
    \leq CR^{(n+1)/n-\nu}=o(R^{-1+\gamma}).
\end{align*}
Hence, $\widetilde\omega_R$ is K\"ahler. This also proves \eqref{e:exact} and gives $\widetilde\omega_R\geq\frac12\omega_R$ for all sufficiently large $R$.
By elliptic regularity, $u_R$ is smooth.
\end{proof}

\subsection{Proof of Theorem~\ref{t:main}}
\label{ss:main}

We first identify $\widetilde g_R$ with the Cheng--Yau metric.

\begin{proposition}
\label{p:CYid}
For every sufficiently large $R$, the metric $\widetilde\omega_R$ is the Cheng--Yau metric $\omega_{\CY,R}$ on $M_R$.
\end{proposition}

\begin{proof}
By \eqref{e:exact}, with any fixed $\gamma\in(0,1)$,
\begin{align}
\label{eq:CYclose}
    \lim_{R\to\infty}\sup_{M_R}|\widetilde g_R-g_R|_{g_R}=0.
\end{align}
In particular, $\frac12g_R\leq\widetilde g_R\leq2g_R$ for all sufficiently large $R$, so $\widetilde g_R$ is complete.
The uniqueness theorem of Cheng--Yau \cite{ChengYau,vanC} therefore identifies $\widetilde\omega_R$ with the Cheng--Yau metric on $M_R$.
\end{proof}

By \eqref{eq:CYclose}, $g_{\CY,R}$ and $g_R$ have the same pointed Gromov--Hausdorff limits, so Subsection~\ref{ss:limits} proves \ref{main:ii} of Theorem~\ref{t:main}.
In the situation of \ref{main:iii} and \ref{main:iv}, Subsection~\ref{ss:limits} and \eqref{eq:CYclose} imply that the Einstein metrics $g_{\CY,R_i}$ converge in $C^0$ on compact subsets to the corresponding limit metrics. By standard theory for Einstein metrics (see, e.g., \cite{anderson1990convergence,colding1997ricci}), this upgrades to smooth Cheeger--Gromov convergence.

For \ref{main:i}, fix $K\Subset X$ and put $v_R=(n^{1/n}\epsilon_R)^{-1}u_R$.
For large $R$, the approximate metric is exactly $n^{1/n}\epsilon_Rg_{\TY}$ on a neighborhood of $K$. The bound $\|u_R\|_{\mathcal E_R^{2,\beta}}\leq R^{-\nu}$ from the proof of Theorem~\ref{t:NLsolve}, with $\nu>\frac{n+1}n$ by \eqref{e:nupower}, gives $v_R\to0$ in $C^{2,\beta}$ there, and the Monge--Amp\`ere equation becomes
\begin{align*}
    \log\frac{(\omega_{\TY}+dd^cv_R)^n}{\omega_{\TY}^n}
    =(n+1)n^{1/n}\epsilon_R(\psi_{\TY}+v_R)+c_R.
\end{align*}
Elliptic regularity gives $v_R\to0$ smoothly on $K$. This proves \ref{main:i} with $\Lambda_R=(n^{1/n}\epsilon_R)^{-1}$, since $[\omega_{\TY}]=0$ by construction, and completes the proof of Theorem~\ref{t:main}.

\bibliographystyle{amsplain}
\providecommand{\bysame}{\leavevmode\hbox to3em{\hrulefill}\thinspace}
\providecommand{\MR}{\relax\ifhmode\unskip\space\fi MR }
\providecommand{\MRhref}[2]{\href{http://www.ams.org/mathscinet-getitem?mr=#1}{#2}}
\providecommand{\href}[2]{#2}

\end{document}